\documentclass[11pt,leqno]{amsart}
\usepackage{amsmath,amssymb,amsfonts,amstext,amsthm}
\usepackage{mathtools}
\usepackage{graphicx}
\usepackage[T1]{fontenc}
\usepackage[utf8]{inputenc}
\usepackage{lmodern,microtype}
\usepackage{parskip}
\usepackage[pagebackref,colorlinks]{hyperref}

\allowdisplaybreaks[1]
\theoremstyle{plain}
\newtheorem{theorem}{Theorem}
\newtheorem{lemma}[theorem]{Lemma}
\newtheorem{proposition}[theorem]{Proposition}
\newtheorem{corollary}{Corollary}
\theoremstyle{definition}
\newtheorem{remark}[theorem]{Remark}
\numberwithin{equation}{section}

\newcommand{\Ham}{\operatorname{Ham}}
\newcommand{\Tau}{\mathcal{T}}
\newcommand{\MCG}{\operatorname{MCG}}
\newcommand{\id}{\operatorname{id}}
\newcommand{\R}{\mathbb R}

\hypersetup{
  bookmarksdepth=3,
  pdftitle={Bounded classes, entropy and Lp-geometry of area-preserving diffeomorphism groups},
  pdfauthor={Michael Brandenbursky}}

\begin{document}
\raggedbottom
\title[Entropy and $L^p$-geometry of diffeomorphism groups]
{Bounded classes, entropy and $L^p$-geometry of area-preserving diffeomorphism groups}
\author{Michael Brandenbursky}
\thanks{M.B. was partially supported by the Israel Science Foundation grant 823/23.}
\address{Department of Mathematics, Ben-Gurion University of the Negev, Israel}
\email{brandens@bgu.ac.il}
\date{}

\begin{abstract}
Let $\Sigma$ be a disc or a closed orientable surface with area form $\omega$.
Let $\Tau_\Sigma$ denote $\Ham(\Sigma)$ or, when $\Sigma$ is closed,
$\operatorname{Diff}_0(\Sigma,\omega)$.
Homogeneous Gambaudo--Ghys quasimorphisms are primitives of bounded
two-cocycles and give lower bounds for the stable $L^p$-norm and, in
some cases, for topological entropy. 

In this paper we construct a degree-three analogue
by transferring two-cochain primitives of bounded three-cocycles.
On a $2^{\aleph_0}$-dimensional space $\mathcal P$ of such primitives,
the map $e\mapsto[\delta e]$ into the third reduced exact bounded
cohomology of $\Tau_\Sigma$ is injective. Before transfer, we obtain a degree-two
analogue of the Bestvina--Fujiwara curve-graph estimate.
Each $e\in\mathcal P$ gives a
quasi-cocycle extending the construction of Gal and K\k{e}dra. Its
stabilized oscillation norm defines a conjugation-invariant function
$\lambda_e$ satisfying
$$
0\le \lambda_e(f)\le C_e\min\{\tau_p(f),h(f)\},\qquad 1\le p\le\infty,
$$
where $\tau_p$ is the stable $L^p$-norm and $h$ is topological entropy.

Every class in the degree-three transfer image admits a primitive $e$
for which $\lambda_e$ satisfies the $L^p$ bound. On the disc and the
sphere we detect positive entropy and $L^p$-undistortion of Hamiltonian
diffeomorphisms conjugate to their inverses. In genus at least two we
detect $L^p$-undistortion of such diffeomorphisms. 
Every homogeneous quasimorphism vanishes on these
examples.
\end{abstract}
\maketitle

\section{Introduction}

The Gambaudo--Ghys construction~\cite{GG} integrates braid group
quasimorphisms over configuration spaces and produces quasimorphisms on transformation
groups of orientable surfaces. Its extensions by
Brandenbursky--Marcinkowski and Kimura give a transfer $\Gamma_b$ with
infinite-dimensional image in degree-three exact bounded
cohomology~\cite{BMtransfer,Kimura,BrAll}.

In this paper we use two-cochain primitives of these classes as degree-three
analogues of Gambaudo--Ghys quasimorphisms. More precisely, 
we construct a conjugation-invariant function $\lambda_e(f)$ by stabilizing the oscillation
of a suitable primitive $e$ along the powers of a diffeomorphism $f$. 
Every class in the image of
$\Gamma_b$ admits a choice of $e$ with $\lambda_e(f)\le A_e\tau_p(f)$,
where $\tau_p$ is the stable $L^p$-norm. For a
$2^{\aleph_0}$-dimensional space $\mathcal P$ of such primitives we also have
$\lambda_e(f)\le B_e h(f)$, where $h$ is topological entropy. On the
disc and the sphere we find such an $e$ with $\lambda_e(f)>0$ for a
Hamiltonian diffeomorphism $f$ conjugate to its inverse. Every
homogeneous quasimorphism vanishes on this $f$.

Let $\Sigma$ be the closed disc $D$ or a closed connected orientable
surface $\Sigma_g$ of genus $g\ge0$, with area form $\omega$ of total area
one. We write $\Tau_\Sigma$ for the Hamiltonian group $\Ham(\Sigma)$ or,
when $\Sigma$ is closed, for the identity component
$\operatorname{Diff}_0(\Sigma,\omega)$ of the group of area-preserving
diffeomorphisms. On $D$ all maps and isotopies are the identity near
$\partial D$.

We use $n$ punctures $z_1,\ldots,z_n$ in the interior of $\Sigma$,
three for $D$, four for $\Sigma_0$, two for $\Sigma_1$ and one for
$\Sigma_g$ when $g\ge2$. We write $EH_b^k$ for exact bounded cohomology
and $\overline{EH}_b^k$ for its reduced version. Throughout,
$\operatorname{im}\Gamma_b$ denotes the degree-three transfer image in
$EH_b^3(\Tau_\Sigma)$ (Subsection~\ref{subsec:transfer}). For $D$, entropy is
computed on the closed disc. As in~\cite{BMentropy}, all logarithms have
base two. The definitions are recalled in Section~\ref{sec:preliminaries}.

In degree two, every homogeneous Gambaudo--Ghys quasimorphism $\psi$ on
$\Tau_\Sigma$ satisfies
$$
|\psi(f)|\le C_\psi\|f\|_1\le C_\psi\|f\|_p,
$$
where $\|f\|_p=d_p(\id,f)$ is the $L^p$-distance from the identity.
This was proved by the author for the disc~\cite[Theorem~2]{BrLp},
jointly with Shelukhin for the sphere~\cite[Corollary~1.5]{BSsphere},
and by Brandenbursky--Marcinkowski--Shelukhin for all
surfaces~\cite[Corollary~1]{BMS}. Brandenbursky and
Marcinkowski~\cite[Theorem~1]{BMentropy} also constructed
infinite-dimensional spaces of homogeneous quasimorphisms satisfying
$|\psi(f)|\le C_\psi h(f)$.
Their proof uses the action on the curve graph.
Theorem~\ref{thm:curve-estimate} gives the corresponding estimate for the
two-cochains defining $\mathcal P$ before transfer.

One motivation for passing to degree three is the $L^p$-undistortion
problem. A diffeomorphism $f$ is \emph{reversible} if $rfr^{-1}=f^{-1}$
for some $r$ in the same group. Every homogeneous quasimorphism $\psi$
vanishes on such an $f$, since
$$\psi(f)=\psi(rfr^{-1})=\psi(f^{-1})=-\psi(f).$$
For the examples in Corollary~\ref{cor:reversible}, the inequality
$\lambda_e(f)>0$ gives $\tau_p(f)>0$ for every $1\le p\le\infty$.
On the disc and the sphere it also gives $h(f)>0$. A Hamiltonian
diffeomorphism is called autonomous if it is the time-one map of a
time-independent Hamiltonian flow.

Let $e\colon\Tau_\Sigma\times\Tau_\Sigma\to\R$ be a two-cochain with bounded
coboundary. Suppose $\sup_{h\in\Tau_\Sigma}|e(h,f)|<\infty$ for each
$f\in\Tau_\Sigma$.
Put
\begin{equation}\label{eq:definition}
L_e(f)=\tfrac12\sup_{h,k\in\Tau_\Sigma}|e(h,f)-e(k,f)|,\qquad
\lambda_e(f)=\lim_{N\to\infty}\frac{L_e(f^N)}{N}.
\end{equation}
The inequality $L_e(fg)\le L_e(f)+L_e(g)+\|\delta e\|_\infty$
implies that $L_e(f^N)+\|\delta e\|_\infty$ is subadditive in $N$.
Thus the limit exists by Proposition~\ref{prop:osc}. We use the same
definition of $L_c$ and $\lambda_c$ for a two-cochain $c$ on any group
whenever its slices are bounded and $\delta c$ is bounded.
Our construction generalizes the Gal--K\k{e}dra cocycle~\cite{GalKedra,GKRefine}
(see Subsection~\ref{subsec:gal-kedra}).
In degree three the $L^p$-estimate depends on the choice of primitive
(see Remark~\ref{rem:primitive-choice}).

\begin{theorem}\label{thm:main-space}
There is a vector space $\mathcal P$ of transferred two-primitives on
$\Tau_\Sigma$ with
$$
\dim\mathcal P=2^{\aleph_0},\qquad
\mathcal P\hookrightarrow\overline{EH}_b^3(\Tau_\Sigma),\quad e\longmapsto[\delta e].
$$
For every $e\in\mathcal P$ there are $C_e,A_e,B_e>0$ such that,
for all $k,f\in\Tau_\Sigma$,
\begin{align}
|e(k,f)|&\le C_e(1+\|f\|_1),\label{eq:theorem-a-raw}\\
0\le\lambda_e(f)&\le\min\{A_e\tau_1(f),\,B_e h(f)\}.
\label{eq:theorem-a-stable}
\end{align}
Every $\xi\in\operatorname{im}\Gamma_b$ admits a transferred primitive
$e_\xi$ with $[\delta e_\xi]=\xi$ and constants $C_\xi,A_\xi>0$ such that,
for all $k,f\in\Tau_\Sigma$ and $1\le p\le\infty$,
\begin{align*}
 |e_\xi(k,f)|&\le C_\xi(1+\|f\|_1),\\
 0\le\lambda_{e_\xi}(f)&\le A_\xi\tau_1(f)\le A_\xi\tau_p(f)\le A_\xi\|f\|_p.
\end{align*}
If $\Sigma\in\{D,\Sigma_0\}$, one can choose $e_\xi$ so that, for some
$B_\xi>0$ and every $f\in\Tau_\Sigma$, one also has
$\lambda_{e_\xi}(f)\le B_\xi h(f)$.
\end{theorem}

To remove the additive constant in~\eqref{eq:theorem-a-raw}, put
$$
e'(k,f)=\frac{\|f\|_1}{1+\|f\|_1}\,e(k,f).
$$
Then $|e'(k,f)|\le C_e\|f\|_1$ and
$|e'(k,f)-e(k,f)|=\frac{|e(k,f)|}{1+\|f\|_1}\le C_e $.
Thus $[\delta e']=[\delta e]$ and $\lambda_{e'}=\lambda_e$ by
Proposition~\ref{prop:osc}.

\begin{corollary}\label{cor:reversible}
\textup{(i)} For each $\Sigma\in\{D,\Sigma_0\}$ one can choose $\mathcal P$
as in Theorem~\ref{thm:main-space} so that there exist $e\in\mathcal P$
and a reversible $f\in\Ham(\Sigma)$ with $\lambda_e(f)>0$.
In particular, $0\ne[\delta e]\in\overline{EH}_b^3(\Tau_\Sigma)$,
$h(f)>0$ and $f$ is non-autonomous.

\textup{(ii)} For each $g\ge 2$ there exist a one-point transferred
primitive $e_*$ and a constant $C>0$ such that
$0\ne[\delta e_*]\in\overline{EH}_b^3(\Tau_{\Sigma_g})$ and
$\lambda_{e_*}(f)\le C\tau_1(f)$ for every $f\in\Tau_{\Sigma_g}$.
There are infinitely many distinct reversible non-autonomous
diffeomorphisms $f_j\in\Ham(\Sigma_g)$ such that
$\lambda_{e_*}(f_j)>0$ for every $j$.

All the diffeomorphisms in \textup{(i)} and \textup{(ii)} 
are $L^p$-undistorted for $1\le p\le\infty$.
\end{corollary}

Write $\Sigma_{g,n}$ for the genus-$g$ surface with $n$ punctures.
For $\Sigma=\Sigma_g$ put $\Sigma'=\Sigma_{g,n}$. For $\Sigma=D$, cap
the three-punctured disc with a once-punctured disc and put $\Sigma'=\Sigma_{0,4}$.
Let $\mathcal C=\mathcal C(\Sigma')$ be its curve graph, with distance
$\mathbf d_{\mathcal C}$. For an isometry $q$ of $\mathcal C$ and any
vertex $\beta$, its stable translation length is
$$
\tau_{\Sigma'}(q)=\lim_{N\to\infty}
\frac{\mathbf d_{\mathcal C}(\beta,q^N(\beta))}{N},
$$
which is independent of $\beta$. For homogeneous
Bestvina--Fujiwara quasimorphisms on mapping class groups,
Brandenbursky and Marcinkowski~\cite[Lemma~4.3]{BMentropy} obtained
$|\psi(q)|\le C_\psi\tau_{\Sigma'}(q)$. The following theorem gives
a degree-two analogue of the Bestvina--Fujiwara curve-graph estimate.

Let $B_n(\Sigma)$ be the braid group on $n$ strands and $P_n(\Sigma)$
its pure subgroup. The image of the Birman homomorphism
$$j_n:B_n(\Sigma)\to\MCG(\Sigma,n)$$
is denoted by $K(\Sigma,n)$. Here $\MCG(\Sigma,n)$ is the mapping
class group of $\Sigma$ with $n$ punctures (Subsection~\ref{subsec:transfer}).
The action of $K(\Sigma,n)$ on $\mathcal C$ factors through
$\pi:K(\Sigma,n)\to\Lambda$, 
where $\Lambda$ is the modular group $\mathrm{PSL}_2(\mathbb Z)$
for $D$ and $\Sigma_0$, $B_2(\Sigma_1)/Z(B_2(\Sigma_1))$ for $\Sigma_1$,
and $\MCG(\Sigma_g,1)$ for $g\ge2$. Here $Z(G)$ denotes the center of
a group $G$. Put $\mathcal N=\pi(j_n(P_n(\Sigma)))$. 
For $q\in j_n(P_n(\Sigma))$,
write $|q|$ for the word length of $\pi(q)$ with respect to a finite generating
set of $\mathcal N$. 

\begin{theorem}\label{thm:curve-estimate}
\textup{(i)} For some vertex $\beta\in\mathcal C$ there is a family
$(c_i^\Lambda)_{i\in I}$ of two-cochains on $\Lambda$, $|I|=2^{\aleph_0}$,
with $\|\delta c_i^\Lambda\|_\infty<\infty$. For each $i\in I$ there
is $C_i>0$ such that, for all $q',q\in\Lambda$,
\begin{align}
|c_i^\Lambda(q',q)|&\le C_i\bigl(1+\mathbf d_{\mathcal C}(\beta,q(\beta))\bigr),
\label{eq:ambient-curve-bound}\\
\lambda_{c_i^\Lambda}(q)&\le C_i\tau_{\Sigma'}(q).\notag
\end{align}
For some $H\le\mathcal N$ isomorphic to the free group $F_2$ of rank two,
the restrictions $[(\delta c_i^\Lambda)|_H]$, $i\in I$, are linearly
independent in $\overline{EH}_b^3(H)$.

\textup{(ii)} For each degree-three class $\xi\in\operatorname{im}\Gamma_b$
there is a two-cochain $c_\xi$ on $j_n(P_n(\Sigma))$ 
with $\|\delta c_\xi\|_\infty<\infty$ such that, for some $C>0$ and all $q',q$ in this group,
$$
 \Gamma_b[\delta c_\xi]=\xi,\qquad |c_\xi(q',q)|\le C|q|.
$$
For $\Sigma\in\{D,\Sigma_0\}$ there is $K_\xi>0$ such that for every
vertex $\beta\in\mathcal C(\Sigma_{0,4})$ one can choose $c_\xi$ also satisfying
\begin{align}
|c_\xi(q',q)|&\le K_\xi\mathbf d_{\mathcal C}(\beta,q(\beta)),
\label{eq:farey-primitive}\\
\lambda_{c_\xi}(q)&\le K_\xi\tau_{\Sigma_{0,4}}(\pi(q)).\notag
\end{align}
\end{theorem}

Both parts of Theorem~\ref{thm:curve-estimate} enter the proof of our main
result, Theorem~\ref{thm:main-space}. After transfer, the word-length bounds
give the $L^p$-estimates by~\cite[Theorem~1]{BMS}. The bounds
\eqref{eq:ambient-curve-bound} and~\eqref{eq:farey-primitive} give the
entropy estimates by Lemma~\ref{lem:drift}.
The restrictions to $H$ are used to prove linear independence of the transferred classes.

\textbf{Acknowledgments.}
The author acknowledges the support of Israel Science Foundation grant
823/23 and thanks the Department of Mathematics at Ben-Gurion University
of the Negev for excellent working conditions.

The research direction and the idea of using primitives of transferred
degree-three classes to study $L^p$-undistortion and topological entropy
are due to the author. The author used ChatGPT Astra for
computational exploration, algebraic checks, 
assistance in the proofs of Lemma \ref{lem:tree-primitive}, 
Lemma \ref{lem:path-primitive} and Theorem \ref{thm:curve-estimate},
assistance in verifying parts of the proofs, and editorial assistance.

\section{Preliminaries}\label{sec:preliminaries}

\subsection{The \texorpdfstring{$L^p$}{Lp}-metrics}
Fix a Riemannian metric on $\Sigma$. For a smooth isotopy
$\phi=\{f_t\}_{0\le t\le1}\subset\Tau_\Sigma$ put
$X_t=\dot f_t\circ f_t^{-1}$. Following~\cite[Section~1.A.2]{BSautonomous}
and~\cite[Section~1.2.1]{BMS}, for $1\le p<\infty$ define
$$
\ell_p(\phi)=\int_0^1\left(\int_{\Sigma}|X_t(x)|^p\,\omega\right)^{1/p}dt,
\qquad \ell_\infty(\phi)=\int_0^1\sup_{x\in\Sigma}|X_t(x)|\,dt.
$$
Here $|X_t(x)|$ is the Riemannian length of the tangent vector.
Since $f_t$ preserves $\omega$, one obtains the same integral by replacing
$X_t(x)$ with $\dot f_t(x)$. For $1\le p\le\infty$ put
$$
\|f\|_p=\inf_{\substack{\phi=\{f_t\}\\ f_0=\id,\ f_1=f}}\ell_p(\phi),
\qquad d_p(f,g)=\|gf^{-1}\|_p,\qquad \tau_p(f)=\lim_{N\to\infty}\frac{\|f^N\|_p}{N}.
$$
The infimum is over smooth isotopies in $\Tau_\Sigma$. The distance
$d_p$ is right-invariant. Subadditivity gives the limit defining
$\tau_p$, and $f$ is \emph{undistorted} if $\tau_p(f)>0$.
Since $\int_\Sigma\omega=1$, H\"older's inequality gives
$\ell_1(\phi)\le \ell_p(\phi)$ for $1<p<\infty$. For $p=\infty$ this follows
from $\int_\Sigma |X_t|\,\omega\le\sup_\Sigma |X_t|$. Hence
$$
\|f\|_1\le\|f\|_p,\qquad\tau_1(f)\le\tau_p(f)\le\|f\|_p\qquad(1\le p\le\infty).
$$

\subsection{Bounded cohomology and primitives}
We regard groups as discrete and use trivial real coefficients unless
a coefficient module is specified. Write $1$ for the identity of a group $G$,
and put $C_b^0(G;\R)=C^0(G;\R)=\R$. For $k\ge1$, let $C^k(G;\R)$
be the space of functions $c\colon G^k\to\R$, and let $C_b^k(G;\R)$
be the subspace of bounded functions, with
$\|c\|_\infty=\sup_{g_1,\ldots,g_k\in G}|c(g_1,\ldots,g_k)|$.
We use the inhomogeneous differential. It is zero in degree zero and,
for $k\ge1$, is given by
$$
\begin{aligned}
&(\delta c)(g_1,\ldots,g_{k+1})=c(g_2,\ldots,g_{k+1})+\\
&\sum_{i=1}^k(-1)^ic(g_1,\ldots,g_{i-1},g_i g_{i+1},g_{i+2},\ldots,g_{k+1})+(-1)^{k+1}c(g_1,\ldots,g_k).
\end{aligned}
$$
In particular, for a one-cochain $u\colon G\to\R$ and a two-cochain
$e\colon G\times G\to\R$,
$$
\begin{aligned}
(\delta u)(g,h)&=u(h)-u(gh)+u(g),\\
(\delta e)(g,h,k)&=e(h,k)-e(gh,k)+e(g,hk)-e(g,h).
\end{aligned}
$$
The cohomology of $C^*(G;\R)$ is $H^*(G;\R)$, and that of
$C_b^*(G;\R)$ is $H_b^*(G;\R)$. The inclusion of the bounded
subcomplex induces the comparison map. Its kernel is
$$
EH_b^k(G)=\ker\bigl(H_b^k(G;\R)\longrightarrow H^k(G;\R)\bigr).
$$
Write $\|\xi\|$ for the infimum of $\|B\|_\infty$ over bounded
cocycles representing $\xi\in H_b^k(G;\R)$. The quotient by the
classes with $\|\xi\|=0$ is $\overline H_b^k(G;\R)$, with the induced
norm also denoted by $\|\cdot\|$. Put
$$
\overline{EH}_b^k(G)=\operatorname{im}\bigl(EH_b^k(G)\longrightarrow\overline H_b^k(G;\R)\bigr).
$$
A \emph{primitive} of a bounded three-cocycle $B$ is a two-cochain $e$
with $\delta e=B$. A primitive of a class $\xi\in EH_b^3(G)$ satisfies
$[\delta e]=\xi$. We use the same convention in $\overline{EH}_b^3(G)$,
taking the class in reduced bounded cohomology. In particular,
$$
\delta e=B,\quad 0\ne[B]\in H_b^3(G;\R)\quad\Longrightarrow\quad \|e\|_\infty=\infty .
$$
See~\cite{Frigerio} for the bounded-cohomology facts used below.

\subsection{Homogeneous quasimorphisms}
A quasimorphism is a function $\psi:G\to\R$ with bounded coboundary.
Its defect is
$$
 \|\delta\psi\|_\infty=\sup_{g,h\in G}|\psi(gh)-\psi(g)-\psi(h)| .
$$
The quasimorphism $\psi$ is homogeneous if $\psi(g^m)=m\psi(g)$ for
all $g\in G$ and $m\in\mathbb Z$. A homogeneous quasimorphism is
conjugation-invariant. Hence,
$$
rfr^{-1}=f^{-1}\quad\Longrightarrow\quad\psi(f)=\psi(rfr^{-1})=\psi(f^{-1})=-\psi(f),\quad \psi(f)=0.
$$
This is a degree-two motivation for studying two-cochain primitives
of bounded degree-three classes.
For more properties of quasimorphisms, see~\cite{CalegariScl}.

\subsection{The Birman homomorphism and the transfer}\label{subsec:transfer}
We use the notation of~\cite[Sections~2.A--2.C]{BMentropy}.
For $n\ge1$ let
$$
X_n(\Sigma)=\{(x_1,\ldots,x_n)\in(\Sigma\setminus\partial\Sigma)^n:x_i\ne x_j\text{ if }i\ne j\}.
$$
Put $X=X_n(\Sigma)$, fix $z=(z_1,\ldots,z_n)\in X$ and write $Z=\{z_1,\ldots,z_n\}$.
Write $\omega^n$ for the product volume form on $X_n(\Sigma)$ obtained
from $\omega$ in the $n$ coordinates. It has total volume one and is preserved by the diagonal
action $f(x)=(f(x_1),\ldots,f(x_n))$ of $\Tau_\Sigma$. For a measurable $E\subset X_n(\Sigma)$ write
$\omega^n(E)=\int_E\omega^n$. In particular, $\omega(U)=\int_U\omega$ for $U\subset\Sigma$ measurable.
Write $\MCG(\Sigma,n)$ for the orientation-preserving
mapping class group of $\Sigma\setminus Z$ relative to $\partial\Sigma$.
We represent its elements by maps of $\Sigma$ preserving $Z$ setwise.
Following~\cite[Section~2.B]{BMentropy}, let
$F:\MCG(\Sigma,n)\longrightarrow\MCG(\Sigma),\quad K(\Sigma,n)=\ker F$,
where $F$ fills in all $n$ punctures and $\MCG(\Sigma)$ is the mapping
class group of the unpunctured surface.

The pure braid group is $P_n(\Sigma)=\pi_1(X_n(\Sigma),z)$. The full braid
group $B_n(\Sigma)$ is the fundamental group of the unordered configuration
space $X_n(\Sigma)/S_n$ based at $Z$, where $S_n$
is the symmetric group. Represent a braid $b\in B_n(\Sigma)$ by
a loop $t\mapsto f_t(Z)$, where $f_t$ is an isotopy of $\Sigma$ with
$f_0=\id$. The Birman homomorphism is
$$
j_n:B_n(\Sigma)\longrightarrow K(\Sigma,n),\qquad j_n(b)=[f_1].
$$
It is onto, and $j_n(P_n(\Sigma))$ consists of the classes in
$K(\Sigma,n)$ fixing each puncture $z_i$~\cite[Section~2.B.1]{BMentropy}.
For fixed $b$, the class $[f_1]$ is independent of the isotopy by the evaluation fibration
\cite[Section~3.3]{BMvolume}. We compose maps by $fg=f\circ g$ and
multiply based loops by traversing the right factor first.

For closing paths on $D,\Sigma_0,\Sigma_1$ use the Euclidean disc, round
sphere and flat torus of area one, respectively~\cite{Moser}. The
$L^p$-norm may use any fixed Riemannian metric.
For almost every $x\in X$, the constant-speed minimizing geodesics from
$z_i$ to $x_i$ are unique and form a path $s_x$ in $X$~\cite[Section~1.2.4]{BMS,BSsphere}.
By local isotopy extension, choose smooth closing maps $h_x$, measurably
in $C^1$, whose isotopies move $z$ along $s_x$. Thus $h_x(z_i)=x_i$.
For $f\in\Tau_\Sigma$ and almost
every $x\in X_n(\Sigma)$, set~\cite[Section~2.B]{BMentropy}
$$
\gamma(f,x)=[h_{f(x)}^{-1}\circ f\circ h_x]\in j_n(P_n(\Sigma)).
$$
Indeed, $h_x,f,h_{f(x)}$ are isotopic to $\id$ and
$f(h_x(z_i))=f(x_i)=h_{f(x)}(z_i)$ for each $i$.
For an isotopy $\phi=\{f_t\}$ from $\id$ to $f$, let $b_{\phi,x}\in P_n(\Sigma)$ be the pure braid
represented by the loop obtained by following $s_x$, then $t\mapsto f_t(x)$,
and then $s_{f(x)}$ backwards. By the definition of $j_n$,
$j_n(b_{\phi,x})=\gamma(f,x)$.
Thus $j_n(b_{\phi,x})$ is independent of the isotopy $\phi$.
Inserting $h_{g(x)}h_{g(x)}^{-1}$ between $f$ and $g$ gives
$$
\gamma(fg,x)=\gamma(f,g(x))\,\gamma(g,x).
$$
On the torus the Birman exact sequence gives
$$
1\longrightarrow Z(B_2(\Sigma_1))\longrightarrow B_2(\Sigma_1)\xrightarrow{j_2} K(\Sigma_1,2)\longrightarrow1.
$$
The center is $\mathbb Z^2$, generated by translating the two strands
together around the two coordinate circles. We identify $K(\Sigma_1,2)$
with $B_2(\Sigma_1)/Z(B_2(\Sigma_1))$ by this sequence. Its subgroup
$j_2(P_2(\Sigma_1))=P_2(\Sigma_1)/Z(B_2(\Sigma_1))$ is free of rank
two and has index two~\cite[Theorem~2.4 and Sections~5.3--5.4]{Kimura}.

For $n=1$ and $g\ge2$, $j_1$ identifies $\pi_1(\Sigma_g,z)$
with $K(\Sigma_g,1)$ by the Birman exact sequence. We use
$$
\begin{array}{c|cccc}
       \text{surface}&D&\Sigma_0&\Sigma_1&\Sigma_g,\ g\ge2\\ \hline
       n&3&4&2&1
\end{array}
$$
Write $B_3=B_3(D)$. On the disc, the cochains used below factor through
$B_3/Z(B_3)$, as explained in Subsection~\ref{subsec:curve-groups}.
As in~\cite{BrAll,BrNonGG}, a prime denotes transfer on cochains.
Write $\Gamma'$ for the transfer of ordinary cochains whenever the integral
below exists, $\Gamma'_b$ for its restriction to bounded cochains and
$\Gamma_b$ for the induced map in bounded cohomology~\cite{BMtransfer}.
The map of Brandenbursky--Marcinkowski and Kimura's map on
configurations~\cite[Sections~3 and~5]{Kimura} extend the Gambaudo--Ghys
construction~\cite{GG}. See also~\cite{BrAll}.
For $c\in C^k(j_n(P_n(\Sigma));\R)$ and $f_1,\ldots,f_k\in\Tau_\Sigma$ put
$$
(\Gamma'c)(f_1,\ldots,f_k)=\int_X c\bigl(\gamma(f_1,f_2\cdots f_k(x)),\ldots,\gamma(f_k,x)\bigr)\,\omega^n
$$
whenever the integral converges absolutely for every tuple. The argument
of $c$ in position $j$ is $\gamma(f_j,(f_{j+1}\cdots f_k)(x))$,
with the empty product equal to $\id$. For a braid quasimorphism
$\psi$, the degree-one formula is the Gambaudo--Ghys integral before
homogenization,
$$
(\Gamma'\psi)(f)=\int_X\psi(\gamma(f,x))\,\omega^n .
$$
In degree two, writing $e=\Gamma'c$, we have
\begin{equation}\label{eq:transfer-slice}
 e(k,f)=\int_X c\bigl(\gamma(k,f(x)),\gamma(f,x)\bigr)\,\omega^n .
\end{equation}
For a cochain on $K(\Sigma,n)$ we use its restriction to $j_n(P_n(\Sigma))$.
For a cochain $c$ on $\Lambda$, its pullback to $K(\Sigma,n)$ is
$(\pi^*c)(q_1,\ldots,q_k)=c(\pi(q_1),\ldots,\pi(q_k))$. We also
write $\pi^*$ for the induced map on cohomology. In both cases
$\Gamma_b$ denotes the transfer after restriction to $j_n(P_n(\Sigma))$.

The bounded transfer commutes with the differential
\cite[Proposition~1.1]{BMtransfer}. For a two-cochain $c$ as
in~\eqref{eq:transfer-slice}, the same identity follows directly.
Let $f,g,h\in\Tau_\Sigma$. Since $h$ preserves $\omega^n$,
the substitution $y=h(x)$ gives
$$
e(f,g)=\int_X c\bigl(\gamma(f,g(y)),\gamma(g,y)\bigr)\,\omega^n
=\int_X c\bigl(\gamma(f,gh(x)),\gamma(g,h(x))\bigr)\,\omega^n .
$$
In $e(fg,h)$ and $e(f,gh)$ we use the cocycle identity to expand
$\gamma(fg,h(x))$ and $\gamma(gh,x)$, respectively. Thus
\begin{align*}
&(\delta e)(f,g,h)=e(g,h)-e(fg,h)+e(f,gh)-e(f,g)=\\
&\int_X c\bigl(\gamma(g,h(x)),\gamma(h,x)\bigr)\omega^n-\int_X c\bigl(\gamma(f,gh(x))\,\gamma(g,h(x)),\gamma(h,x)\bigr)\omega^n+\\
&\int_X c\bigl(\gamma(f,gh(x)),\gamma(g,h(x))\,\gamma(h,x)\bigr)\omega^n-
\int_X c\bigl(\gamma(f,gh(x)),\gamma(g,h(x))\bigr)\,\omega^n=\\
&\int_X(\delta c)\bigl(\gamma(f,gh(x)),\gamma(g,h(x)),\gamma(h,x)\bigr)\,\omega^n=(\Gamma'(\delta c))(f,g,h).
\end{align*}
Thus, if $B=\delta c$ is bounded,
$\delta e=\Gamma'_b B,\thinspace\|\Gamma'_b B\|_\infty\le\|B\|_\infty,\thinspace[\delta e]=\Gamma_b[B]$.
The bounded cohomology map is independent of the choice of
closing paths~\cite[Sections~3.3--3.4]{BMvolume}.
On exact bounded cohomology the transfer is
$$
\Gamma_b:EH_b^k(j_n(P_n(\Sigma)))\longrightarrow EH_b^k(\Tau_\Sigma).
$$
We denote the induced map on the reduced spaces by
$\overline{\Gamma}_b$~\cite{BMtransfer,Kimura}.

\subsection{The action on the curve graph}\label{subsec:curve-groups}

For the three-punctured disc we use $B_3/Z(B_3)$. Under
$B_3=\MCG(D,3)$ the full twist $(\sigma_1\sigma_2)^3$ is the Dehn
twist about the boundary and generates $Z(B_3)$. Here $\sigma_1,\sigma_2$
are the standard Artin generators.
Capping the boundary with a once-punctured disc identifies $B_3/Z(B_3)$
with the subgroup of $\MCG(\Sigma_0,4)$ fixing the puncture in the cap.
This subgroup is isomorphic to $\mathrm{PSL}_2(\mathbb Z)$~\cite[Proposition~2.7 and Section~9.2]{FM}.

For $\Sigma=\Sigma_g$, put $\Sigma'=\Sigma_{g,n}:=\Sigma_g\setminus Z$.
For $\Sigma=D$, the capped surface is $\Sigma'=\Sigma_{0,4}$.
We denote the puncture in the cap by $z_4$. Write
$\mathcal C=\mathcal C(\Sigma')$ for the curve graph and
$\mathbf d_{\mathcal C}$ for the path metric in which each edge has
length one. The vertices of $\mathcal C$ are isotopy classes of
essential nonperipheral simple closed curves. When
$\Sigma'\ne\Sigma_{0,4}$, two distinct vertices are adjacent if and
only if they admit disjoint representatives.

On $\Sigma_{0,4}$, two disjoint essential nonperipheral simple closed
curves cobound an annulus containing no puncture, so they are isotopic.
We therefore use the standard modified curve graph on $\Sigma_{0,4}$.
Two vertices are adjacent if and only if their geometric intersection
number is two, the smallest possible for distinct vertices.
This modified curve graph is the Farey graph~\cite[p.~94]{FM}.
It is the $1$-skeleton of the Farey triangulation of the hyperbolic
plane, with ideal vertices $\mathcal V=\mathbb Q\cup\{\infty\}$.

For a mapping class $q=[f]$ and a simple closed curve $\alpha$, its
action on the isotopy class of $\alpha$ is $q([\alpha])=[f(\alpha)]$.
On $D$ the representative $f$ fixes $\partial D$ pointwise. Its extension
by the identity on the cap defines the action on $\mathcal C(\Sigma_{0,4})$.
The cocycle $\gamma$ takes values in $j_n(P_n(\Sigma))\le K(\Sigma,n)$. The cochains of
Theorem~\ref{thm:curve-estimate}\textup{(i)} are defined on a group $\Lambda$ acting
faithfully on $\mathcal C$. We transfer their pullbacks by the
homomorphism $\pi:K(\Sigma,n)\to\Lambda$ given in the table.
$$
\begin{array}{@{}l@{\quad}l@{\quad}l@{\quad}l@{}}
(\Sigma,n) & K(\Sigma,n) & \Lambda & \pi \\[2pt] \hline
(D,3) & B_3 & B_3/Z(B_3) & q\mapsto qZ(B_3) \\[2pt]
(\Sigma_0,4) & \MCG(\Sigma_0,4) & \mathrm{PSL}_2(\mathbb Z)
&\text{quotient},\; |\ker\pi|=4 \\[2pt]
(\Sigma_1,2) & B_2(\Sigma_1)/Z(B_2(\Sigma_1)) & K(\Sigma_1,2)
& \id \\[2pt]
(\Sigma_g,1),\ g\ge2 & j_1(\pi_1(\Sigma_g,z)) & \MCG(\Sigma_g,1)
&\text{inclusion of }\ker F
\end{array}
$$
In the first two rows $\ker\pi$ acts trivially on every curve class,
so a coset acts by any of its representatives. On the torus $\pi$ is
the identity, and for $g\ge2$ it is the inclusion of $\ker F$ in
$\MCG(\Sigma_g,1)$. Thus $\pi(q)(\alpha)=q(\alpha)$ for every $q\in K(\Sigma,n)$
and $\alpha\in\mathcal C$. On $D$ we have $\pi(j_3(P_3(D)))=P_3(D)/Z(B_3)\cong F_2$.
On the sphere the three nonidentity elements in the kernel of the Farey
graph action induce the permutations $(1\,2)(3\,4)$, $(1\,3)(2\,4)$ and
$(1\,4)(2\,3)$ of the four punctures. Thus each coset of $\ker\pi$
contains exactly one class fixing $z_4$, and $\pi$ maps the stabilizer
of $z_4$ isomorphically onto $\Lambda$~\cite[Proposition~2.7]{FM}.

On the torus the hyperelliptic involution is the only
nonidentity element of $\MCG(\Sigma_1,2)$ acting trivially on curves
\cite[Section~1]{LuoCurve}, \cite[Section~4]{BeMarg}.
It induces $-I$ on $H_1(\Sigma_1;\mathbb Z)$. Each class in $K(\Sigma_1,2)=\ker F$
acts trivially on $H_1(\Sigma_1;\mathbb Z)$, so $K(\Sigma_1,2)$ acts faithfully on $\mathcal C$.
For $g\ge2$, the Birman exact sequence gives
$\Lambda/K(\Sigma_g,1)\cong\MCG(\Sigma_g)$~\cite[Theorem~4.6]{FM}.
The mapping class group of $\Sigma_{g,1}$
acts faithfully on its curve graph~\cite[Section~1]{LuoCurve}.

The subgroup $\mathcal N=\pi(j_n(P_n(\Sigma)))$ is normal in $\Lambda$.
For $D,\Sigma_0,\Sigma_1$ this follows from $P_n(\Sigma)\triangleleft B_n(\Sigma)$
and the surjectivity of $\pi\circ j_n$. For $g\ge2$ we have $\mathcal N=\ker F$.
For $(\Sigma,n)=(D,3),(\Sigma_0,4),(\Sigma_1,2)$, the group
$\mathcal N$ is free of rank two
\cite[Sections~4.1, 5.2 and~5.3]{Kimura}.
In each of these cases we choose a free basis together with its inverses.
For $\Sigma=\Sigma_g$ with $g\ge2$, the map $j_1$ identifies
$\pi_1(\Sigma_g,z)$ with $\mathcal N$.
We use the standard $2g$ surface generators together with their inverses. 
Write $|q|_{\mathcal N}$ for the word length of $q\in\mathcal N$ and put
$$
|q|=|\pi(q)|_{\mathcal N}\qquad(q\in j_n(P_n(\Sigma))).
$$

\section{Proofs}\label{sec:proofs}

\subsection{Preliminary lemmas}\label{sec:algebra}

For an arbitrary group $G$ and $e\in C^2(G;\R)$, use
\eqref{eq:definition} with $h,k,f\in G$.

\begin{proposition}\label{prop:osc}
Suppose $\|\delta e\|_\infty<\infty$ and $L_e(g)<\infty$ for every $g$.
Then $\lambda_e$ exists and
$$
\lambda_e(hg^kh^{-1})=|k|\lambda_e(g)\qquad (g,h\in G,\ k\in\mathbb Z).
$$
Adding a bounded two-cochain to $e$ does not change $\lambda_e$.
\end{proposition}

\begin{proof}
Put $B=\delta e$ and $D_e=\|B\|_\infty$. By the formula for $\delta e$,
\begin{equation}\label{eq:cochain-defect}
e(k,gh)=e(k,g)+e(kg,h)-e(g,h)+B(k,g,h).
\end{equation}
Subtract the same identity at $k'$. The term $e(g,h)$ cancels, so
\begin{align*}
|e(k,gh)-e(k',gh)|
&\le |e(k,g)-e(k',g)|+|e(kg,h)-e(k'g,h)|+2D_e\\
&\le 2L_e(g)+2L_e(h)+2D_e .
\end{align*}
Taking the supremum over $k,k'$ and dividing by two gives
$$
 L_e(gh)\le L_e(g)+L_e(h)+D_e .
$$
For inversion, take $h=g^{-1}$ in~\eqref{eq:cochain-defect} and solve
for $e(k,g)$. We get
$$
e(k,g)=e(k,1)-e(kg,g^{-1})+e(g,g^{-1})-B(k,g,g^{-1}).
$$
Again subtract the identity at $k'$ and take half the supremum. This gives
$L_e(g)\le L_e(1)+L_e(g^{-1})+D_e$. Replacing $g$ by $g^{-1}$ gives
the reverse estimate, hence
$$
|L_e(g)-L_e(g^{-1})|\le L_e(1)+D_e.
$$
Applying the product inequality twice gives
$$
L_e(hg^Nh^{-1})\le L_e(h)+L_e(g^Nh^{-1})+D_e\le L_e(h)+L_e(g^N)+L_e(h^{-1})+2D_e.
$$
For the reverse bound, write $g^N=h^{-1}(hg^Nh^{-1})h$.
Applying the same inequality twice gives
$$
\begin{aligned}
L_e(g^N)&\le L_e(h^{-1})+L_e\bigl((hg^Nh^{-1})h\bigr)+D_e\\
&\le L_e(h^{-1})+L_e(hg^Nh^{-1})+L_e(h)+2D_e.
\end{aligned}
$$
Combining the two bounds, we obtain
$$
\bigl|L_e(hg^Nh^{-1})-L_e(g^N)\bigr|\le L_e(h)+L_e(h^{-1})+2D_e.
$$
The right-hand side is independent of $N$.
The sequence $L_e(g^N)+D_e$ is subadditive. Hence Fekete's lemma gives
$$
\lambda_e(g)=\lim_{N\to\infty}\frac{L_e(g^N)}N=\inf_{N\ge1}\frac{L_e(g^N)+D_e}{N}.
$$
Taking subsequences gives homogeneity for positive powers. Dividing the
preceding inequalities, with $g$ replaced by $g^N$ where necessary, by $N$
gives invariance under inversion and conjugation. For any two cochains
satisfying the hypotheses, the triangle inequality for oscillation gives
$$
|L_e(g)-L_{e'}(g)|\le L_{e-e'}(g),\qquad
|\lambda_e(g)-\lambda_{e'}(g)|\le\lambda_{e-e'}(g).
$$
For $b\in C_b^2(G;\R)$ we have $L_b(g)\le\|b\|_\infty$.
Thus $\lambda_b=0$ and $\lambda_{e+b}=\lambda_e$.
\end{proof}

To construct the primitives we use homogeneous coordinates on vertices.
If $G$ acts on a set $\mathcal V$, an invariant homogeneous $k$-cochain is a
function $P\colon \mathcal V^{k+1}\to\R$ such that
$P(gv_0,\ldots,gv_k)=P(v_0,\ldots,v_k)$.
Its differential omits one vertex at a time,
$$
(\delta P)(v_0,\ldots,v_{k+1})=\sum_{j=0}^{k+1}(-1)^jP(v_0,\ldots,\widehat v_j,\ldots,v_{k+1}).
$$
It is alternating if
$P(v_{\nu(0)},\ldots,v_{\nu(k)})=\operatorname{sgn}(\nu) P(v_0,\ldots,v_k)$ 
for every permutation $\nu$. An invariant
alternating primitive of $B$ is an invariant alternating $P$ with
$\delta P=B$. For $\mathcal V=G$ with the action by left multiplication, the homogeneous
form of a group cochain $c\in C^k(G;\R)$ is
$$
\widetilde c(v_0,\ldots,v_k)=c(v_0^{-1}v_1,\ldots,v_{k-1}^{-1}v_k).
$$
Conversely, evaluate on $(1,g_1,g_1g_2,\ldots,g_1\cdots g_k)$ to
recover the group cochain. These formulas commute with $\delta$ and
preserve the supremum norm. Alternation of vertex cochains commutes
with $\delta$ and induces the identity in bounded
cohomology~\cite[Proposition~4.26]{Frigerio}. Here alternation means
averaging $\operatorname{sgn}(\nu)P(v_{\nu(0)},\ldots,v_{\nu(k)})$
over all permutations of the $k+1$ vertices. Hence each bounded class
has a representative whose homogeneous form is alternating.

We first construct the alternating primitive on the free group used in
Theorem~\ref{thm:curve-estimate}\textup{(i)}.

\begin{lemma}\label{lem:tree-primitive}
Let $F_r$ be the free group of finite rank $r$ with the word metric $d$ of a free basis.
Every bounded invariant alternating three-cocycle $B$ on the vertices of its Cayley tree
has an invariant alternating primitive $P$ satisfying
\begin{equation}\label{eq:tree-primitive}
\delta P=B,\qquad |P(x,y,z)|\le 3\|B\|_\infty\min\{d(x,y),d(y,z),d(z,x)\}.
\end{equation}
\end{lemma}
\begin{proof}
Since $H^3(F_r;\R)=0$, choose an invariant primitive of $B$ on triples
of vertices and let $P_0$ be its alternation. Since
alternation commutes with $\delta$ and $B$ is alternating, we have
$\delta P_0=B$.

Let $x=v_0,\ldots,v_k=y$ be the geodesic from $x$ to $y$ in the
Cayley tree. For $t\in F_r$ put
$$
D_t(x,y)=\sum_{j=0}^{k-1}P_0(t,v_j,v_{j+1})-P_0(t,x,y).
$$
Fix $x,y$. Summing $\delta P_0=B$ on the quadruples
$(t,x,v_j,v_{j+1})$, the terms
$P_0(t,x,v_{j+1})-P_0(t,x,v_j)$ sum to $P_0(t,x,y)$.
Hence
$$
D_t(x,y)=\sum_{j=0}^{k-1}P_0(x,v_j,v_{j+1})-\sum_{j=0}^{k-1}B(t,x,v_j,v_{j+1}).
$$
The first sum depends only on the path from $x$ to $y$. Thus
$$
\sup_{t\in F_r}|D_t(x,y)|\le \left|\sum_{j=0}^{k-1}P_0(x,v_j,v_{j+1})\right|+k\|B\|_\infty<\infty.
$$
We may therefore put
$$
v(x,y)=\frac12\left(\sup_{t\in F_r}D_t(x,y)+\inf_{t\in F_r}D_t(x,y)\right).
$$

The geodesic from $y$ to $x$ is $v_k,\ldots,v_0$. Since $P_0$ is
alternating,
$$
D_t(y,x)=\sum_{j=0}^{k-1}P_0(t,v_{j+1},v_j)-P_0(t,y,x)=-D_t(x,y).
$$
It follows that
$$
\sup_t D_t(y,x)=-\inf_t D_t(x,y),\qquad \inf_t D_t(y,x)=-\sup_t D_t(x,y).
$$
Averaging gives $v(y,x)=-v(x,y)$.

For $s\in F_r$, the geodesic from $sx$ to $sy$ is
$sv_0,\ldots,sv_k$. By invariance of $P_0$,
$$
D_{st}(sx,sy)=\sum_{j=0}^{k-1}P_0(st,sv_j,sv_{j+1})-P_0(st,sx,sy)=D_t(x,y).
$$
Since $t\mapsto st$ is a bijection of $F_r$, taking the supremum and
the infimum gives $v(sx,sy)=v(x,y)$. Finally, if $d(x,y)=1$, then
$$D_t(x,y)=P_0(t,x,y)-P_0(t,x,y)=0$$ 
for every $t$, so $v(x,y)=0$. Put $P=P_0+\delta v$. Thus
$$
P(x,y,z)=P_0(x,y,z)+v(y,z)-v(x,z)+v(x,y).
$$
The cochain $P$ is invariant and alternating, and $\delta P=B$.

Suppose that $y,z$ are adjacent. Removing the edge $(y,z)$ separates
the tree into two components. Since $|P(x,y,z)|=|P(x,z,y)|$, we may
interchange $y$ and $z$ and assume that $x$ lies in the component
containing $y$. The geodesic from $x$ to $z$ then passes through $y$
and crosses the edge $(y,z)$. Its edge sum differs from that for the
geodesic from $x$ to $y$ by the single term $P_0(t,y,z)$. By the
definition of $D_t$ and the identity $\delta P_0=B$, we obtain
$$
\begin{aligned}
D_t(x,z)-D_t(x,y)
&=P_0(t,y,z)-P_0(t,x,z)+P_0(t,x,y)\\
&=P_0(x,y,z)-B(t,x,y,z).
\end{aligned}
$$
In particular, for every $t$,
$$
D_t(x,y)+P_0(x,y,z)-\|B\|_\infty\le D_t(x,z)\le D_t(x,y)+P_0(x,y,z)+\|B\|_\infty.
$$
Take the supremum over $t$ in these inequalities, and likewise the
infimum. Averaging the two bounds gives
$$
|v(x,z)-v(x,y)-P_0(x,y,z)|\le\|B\|_\infty.
$$
Since $v(y,z)=0$, the left-hand side equals $|P(x,y,z)|$.

For arbitrary $y,z$, let $y=y_0,\ldots,y_m=z$ be their geodesic.
By $\delta P=B$,
\begin{align*}
P(x,y,y_{j+1})-P(x,y,y_j)
&=B(x,y,y_j,y_{j+1})-P(y,y_j,y_{j+1})\\
&\quad +P(x,y_j,y_{j+1}).
\end{align*}
Since $y_j,y_{j+1}$ are adjacent, each term on the right has absolute
value at most $\|B\|_\infty$. Summing over $j$ and using $P(x,y,y)=0$
gives
$$
|P(x,y,z)|\le 3m\|B\|_\infty=3\|B\|_\infty d(y,z).
$$
By alternation, the same bound holds with $d(x,y)$ or $d(z,x)$ in
place of $d(y,z)$. This proves~\eqref{eq:tree-primitive}.
\end{proof}

For Theorem~\ref{thm:curve-estimate}\textup{(ii)} we apply the next lemma
to the Cayley graph of $\pi_1(\Sigma_g)$ for $g\ge2$ and to the Farey
graph for $D$ and $\Sigma_0$.

Let a group act by automorphisms on a connected graph with vertex set $\mathcal V$
and unit-edge path metric $d$.
Let $P:\mathcal V^3\to\R$ be invariant and alternating, and put $B=\delta P$.
For an edge path $s=(v_0,\ldots,v_j)$ put
$$
|s|=j,\qquad I_x(s)=\sum_{i=0}^{j-1}P(x,v_i,v_{i+1}).
$$

\begin{lemma}\label{lem:path-primitive}
Suppose $B$ is bounded and, for some $K\ge0$,
\begin{equation}\label{eq:path-loop-bound}
 |I_x(s)|\le K|s|
 \qquad\text{for every closed edge path $s$ and every $x\in \mathcal V$.}
\end{equation}
Then there is an invariant cochain $Q\colon \mathcal V^3\to\R$ such that
$$
\delta Q=B,\qquad |Q(x,y,z)|\le(2K+\|B\|_\infty)d(y,z).
$$
\end{lemma}

\begin{proof}
Fix $t\in \mathcal V$ and give each oriented edge $(u,w)$ the weight
$K+P(t,u,w)$. By~\eqref{eq:path-loop-bound}, every closed edge path
$s$ has weight $K|s|+I_t(s)\ge0$. Since the graph is
connected and each edge has both orientations, Gollin's version of
Gallai's theorem~\cite[Theorem~6.2.20]{Gollin} applies. The potential
constructed in its proof is the finite function
$$
v(t,u)=\inf_{s:t\to u}\bigl(K|s|+I_t(s)\bigr),\qquad v(t,t)=0.
$$
It satisfies $v(t,w)-v(t,u)\le K+P(t,u,w)$ on every oriented edge.
Applying this inequality to $(w,u)$ and using
$P(t,w,u)=-P(t,u,w)$ gives
$$
|v(t,w)-v(t,u)-P(t,u,w)|\le K.
$$
For each element $g$ of the acting group, $s\mapsto gs$
preserves length and $I_{gt}(gs)=I_t(s)$. Taking infima gives
$v(gt,gu)=v(t,u)$. Thus $Q=P+\delta v$ is invariant and $\delta Q=B$.

Let $s=(y_0,\ldots,y_m)$ be a shortest path from $y$ to $z$, so
$y_0=y$, $y_m=z$ and $m=d(y,z)$. Summing the edge inequality along
$s$ gives, for every $t\in \mathcal V$,
$$
|v(t,z)-v(t,y)-I_t(s)|\le Km.
$$
Since $B=\delta P$ and $P(x,y,y)=0$, we have
\begin{align*}
\sum_{i=0}^{m-1}B(x,y,y_i,y_{i+1})
&=I_y(s)-I_x(s)+\sum_{i=0}^{m-1}\bigl(P(x,y,y_{i+1})-P(x,y,y_i)\bigr)\\
&=I_y(s)-I_x(s)+P(x,y,z).
\end{align*}
Now $Q(x,y,z)=P(x,y,z)+v(y,z)-v(x,z)+v(x,y)$. Using the path
inequality first with $t=y$ and then with $t=x$, and recalling that
$v(y,y)=0$, we obtain
\begin{align*}
&|Q(x,y,z)|\le \left|\sum_{i=0}^{m-1}B(x,y,y_i,y_{i+1})\right|+|v(y,z)-I_y(s)|+\\
&|v(x,z)-v(x,y)-I_x(s)|\le m\|B\|_\infty+Km+Km=(2K+\|B\|_\infty)d(y,z).
\end{align*}
\end{proof}

\subsection{Proof of Theorem~\ref{thm:curve-estimate}}\label{subsec:curve-proof}

Consider an action by isometries on a hyperbolic graph with distance
$d$~\cite{OsinAH}. It is \emph{cobounded} if every vertex is within a
fixed distance of one orbit. It is \emph{acylindrical} if for each $r\ge0$
there are $R,M>0$ such that, whenever $d(x,y)\ge R$, at most $M$ group
elements $g$ satisfy both $d(x,gx)\le r$ and $d(y,gy)\le r$.
An isometry is \emph{loxodromic} if its stable translation length is
positive. An acylindrical action is \emph{non-elementary} if it contains
two loxodromic elements with disjoint pairs of fixed points on the Gromov boundary.

\begin{proof}[Proof of \textup{(i)}]
For $D$ and $\Sigma_0$, choose a simple closed curve on $\Sigma_{0,4}$
separating the punctures $z_1,z_2$ from $z_3,z_4$, and let $\beta$
be its isotopy class. The action of $\Lambda=\mathrm{PSL}_2(\mathbb Z)$
on the Farey graph $\mathcal C(\Sigma_{0,4})$ is acylindrical
by~\cite[Theorems~G(2) and~K]{BHS}. It is transitive on vertices,
hence cobounded. Since the Farey graph has infinite diameter and
$\Lambda$ contains a free subgroup of rank two, the action is
non-elementary by~\cite[Theorem~1.1]{OsinAH}.

On $\Sigma_{1,2}$ let $\beta$ be the class of a separating curve.
A separating curve still separates after filling the punctures. Its two
sides in the closed torus each have one boundary circle and their genera
sum to one, so one side is a disc. This disc contains both punctures
since the curve is essential and nonperipheral. Any two such discs are
ambient isotopic in the closed torus. Inside the target disc, move the
images of $z_1,z_2$ back to $z_1,z_2$, respectively, keeping its boundary
fixed. The resulting class lies in $\mathcal N=j_2(P_2(\Sigma_1))$.
Thus the separating vertices form the orbit
$\mathcal N\beta=\{q(\beta):q\in\mathcal N\}$.

Let $\alpha$ be a nonseparating curve in $\Sigma_{1,2}$. Since
$\Sigma_1\setminus\alpha$ is connected, we can join $z_1$ to $z_2$ by an
embedded arc disjoint from $\alpha$. The boundary of a small regular
neighborhood of this arc is a separating curve disjoint from $\alpha$.
Its class therefore lies in $\mathcal N\beta$ and is adjacent to $[\alpha]$.
Thus every vertex is at distance at most one from $\Lambda\beta$, so
$\Lambda$ acts coboundedly on $\mathcal C(\Sigma_{1,2})$.

The action of $\MCG(\Sigma_1,2)$ on this graph is acylindrical
by~\cite[Theorem~1.3]{Bowditch}, hence so is its restriction to $\Lambda$.
Since the graph has infinite diameter~\cite{MM}, the cobounded
$\Lambda$-action has unbounded orbits. As $\Lambda$ contains
$\mathcal N\cong F_2$, the action is non-elementary
by~\cite[Theorem~1.1]{OsinAH}.

For $g\ge2$, take any vertex $\beta\in\mathcal C(\Sigma_{g,1})$.
The action of $\Lambda$ on this graph is acylindrical, cobounded
and non-elementary~\cite{MM,Bowditch}.

By~\cite[Lemma~2.4]{AMS} there is a symmetric generating set $Y$ of
$\Lambda$ for which the orbit map $q\mapsto q(\beta)$ is a
quasi-isometry from $(\Lambda,d_Y)$ to $\mathcal C$. Here $d_Y$ is
the word metric for $Y$. Thus the action on the Cayley graph is acylindrical and
non-elementary, and for some $A\ge1$,
\begin{equation}\label{eq:curve-Y-comparison}
1+d_Y(q',q)\le A\bigl(1+\mathbf d_{\mathcal C}(q'(\beta),q(\beta))\bigr)\qquad(q',q\in\Lambda).
\end{equation}

For $\Sigma=D$ or $\Sigma=\Sigma_0$, we have
$\Lambda\cong\mathrm{PSL}_2(\mathbb Z)
\cong(\mathbb Z/2)*(\mathbb Z/3)$~\cite{FM}.
For $\Sigma=\Sigma_1$, we have
$\Lambda=B_2(\Sigma_1)/Z(B_2(\Sigma_1))
\cong(\mathbb Z/2)*(\mathbb Z/2)*(\mathbb Z/2)$~\cite{BellingeriGodelle}.
In all three cases $\mathcal N$ has finite index in $\Lambda$, and
$\Lambda$ has no nontrivial finite normal subgroup.
For $g\ge2$, the subgroup $\mathcal N\cong\pi_1(\Sigma_g,z)$ has
infinite index in $\Lambda=\MCG(\Sigma_g,1)$, since the Birman exact
sequence gives $\Lambda/\mathcal N\cong\MCG(\Sigma_g)$. 
In this case $\Lambda$ also has no nontrivial finite normal subgroup. 
Indeed, each element of a finite normal subgroup
commutes with a positive power of every Dehn twist, hence fixes every
curve~\cite[Section~3.3]{FM} and is trivial by faithfulness.

The subgroup $\mathcal N$ is finitely generated, infinite and normal in
$\Lambda$, so its action on $\mathcal C$ is non-elementary
by~\cite[Lemma~7.1]{OsinAH}. By~\cite[Lemma~5.6]{AMS} there is a unique
maximal finite subgroup of $\Lambda$ normalized by $\mathcal N$.
Since $\mathcal N$ is normal in $\Lambda$, every $\Lambda$-conjugate of
this finite subgroup is also normalized by $\mathcal N$. By maximality and uniqueness all these
conjugates coincide. The subgroup is therefore normal in $\Lambda$,
hence trivial.

By~\cite[Definition~5.11 and Lemma~5.12]{AMS}, $\mathcal N$ contains
the loxodromic element required in~\cite[Definition~2.4]{MS}. Thus the
uniform distribution on a finite symmetric generating set of $\mathcal N$
satisfies that definition. Applying~\cite[Theorem~2.5 and Corollary~2.6]{MS}
with two generators gives a free subgroup $H\le\mathcal N$ of rank two,
hyperbolically embedded in $\Lambda$ with respect to $Y$
in the sense of~\cite[Definition~2.1]{FPS}.

By~\cite{Soma,BMtransfer}, choose bounded three-cocycles $B_i$ on $H$
whose homogeneous forms $\widetilde B_i$ are alternating and whose classes
are linearly independent in $\overline{EH}_b^3(H)$, indexed by $I$ with
$|I|=2^{\aleph_0}$. Fix a free basis of $H$. Let $P_i$ be the invariant
alternating primitive of $\widetilde B_i$ from Lemma~\ref{lem:tree-primitive}.
Apply the degree-two extension of Frigerio--Pozzetti--Sisto
\cite[Theorem~4.2]{FPS} to $P_i$, and denote the resulting cochain on
$\Lambda^3$ by $P_i^\Lambda$. It is invariant and alternating, and satisfies
$$
\|\delta P_i^\Lambda\|_\infty<\infty,\qquad\sup_{q_1,q_2,q_3\in H}
|P_i^\Lambda(q_1,q_2,q_3)-P_i(q_1,q_2,q_3)|<\infty.
$$
Put $c_i^\Lambda(q',q)=P_i^\Lambda(1,q',q'q)$ for $q',q\in\Lambda$.
Hence $\|\delta c_i^\Lambda\|_\infty<\infty$ and
$[(\delta c_i^\Lambda)|_H]=[B_i]$ in reduced bounded cohomology.

Fix $q',q\in\Lambda$. If $q=1$, then
$c_i^\Lambda(q',1)=P_i^\Lambda(1,q',q')=0$ by alternation. Suppose $q\ne1$.
Write $d_H$ for the word metric of the chosen free basis of $H$.
Give each $Y$-edge length one and join distinct elements of each left
coset of $H$ by edges of length $1/2$. The resulting path metric
$\widehat d$ on $\Lambda$ is left-invariant. Equivalently, add one
cone vertex for each coset and join it to every element of that coset by
an edge of length $1/4$~\cite[Definition~2.3]{FPS}.

Write $\Lambda/H$ for the set of left cosets of $H$ in $\Lambda$.
Fix one such coset and a representative $\bar q\in\Lambda$. To evaluate
$P_i$ on triples in $H$, first translate $\bar q H$ to
$H$ by $\bar q^{-1}$. The vertices $1,q',q'q$ then become
$$
q'_0=\bar q^{-1},\qquad q'_1=\bar q^{-1}q',\qquad q'_2=\bar q^{-1}q'q .
$$
For this choice of $\bar q$ and each $j=0,1,2$, the set of all
closest points in $H$ to $q'_j$ is
$$
A_j=\bigl\{\widehat q\in H:\widehat d(q'_j,\widehat q)=\min_{q''\in H}\widehat d(q'_j,q'')\bigr\}.
$$
Since left multiplication preserves $\widehat d$, the closest points
of $\bar qH$ to the original vertices are precisely
$\bar q A_0,\bar q A_1,\bar q A_2$, respectively. Each $A_j$ is
nonempty and finite~\cite[Definition~2.1 and Lemma~2.8]{FPS}.

Let $R$ be twice the constant in~\cite[Lemma~2.8]{FPS}, as
in~\cite[Definition~3.7]{FPS}. Let $S_H$ consist of the elements of $H$ reachable
from $1$ in fewer than $R$ steps, allowing all $Y$-edges and allowing
added edges only in cosets different from $H$. Here each edge counts
as one step. By hyperbolic embedding, $S_H$ is finite
\cite[Definition~2.1]{FPS}. It is symmetric since paths can be
reversed and translated by elements of $H$.

For our fixed $q',q$, denote the contribution of $\bar qH$ by
$m_i(\bar qH)$. Choose one $\widehat q_j$ from each $A_j$. The value
assigned to this triple is $P_i(\widehat q_0,\widehat q_1,\widehat q_2)$,
except that it is set to zero if all three differences
$\widehat q_j^{-1}\widehat q_k$, $j<k$, lie in $S_H$. Averaging
these values over all choices gives
$$
m_i(\bar qH)=\frac{1}{|A_0|\,|A_1|\,|A_2|}\sum_{\substack{
\widehat q_0\in A_0,\ \widehat q_1\in A_1,\ \widehat q_2\in A_2\\
\widehat q_j^{-1}\widehat q_k\notin S_H\ \text{for some }j<k}}
P_i(\widehat q_0,\widehat q_1,\widehat q_2).
$$
The denominator counts every triple, including those assigned zero.
Replacing $\bar q$ by $\bar q q''$ with $q''\in H$ translates all
three sets by $(q'')^{-1}$. This preserves the pairwise differences
and, by $H$-invariance, the values of $P_i$. Thus the mean depends
only on the coset.

The extension formula~\cite[Definitions~3.1,~3.5 and proof of
Theorem~4.1]{FPS} and~\cite[Lemma~3.6]{FPS} give
$$
c_i^\Lambda(q',q)=P_i^\Lambda(1,q',q'q)=\sum_{\bar qH\in\Lambda/H}m_i(\bar qH),
$$
and $\bigl|\{\bar qH\in\Lambda/H:m_i(\bar qH)\ne0\}\bigr|\le6$.
Indeed, on a coset omitted in the extension formula every pairwise
difference from $A_0\cup A_1\cup A_2$ lies in $S_H$, so its mean is
zero. The bound of six applies because $P_i$ is alternating and the
rule assigning zero is invariant under permutations of the three vertices.

We bound a single mean. A $Y$-edge joining distinct cosets is a
geodesic avoiding every cone vertex, so its endpoints have projections
to $H$ of uniformly bounded relative diameter~\cite[Lemma~2.8]{FPS}.
For an edge inside a coset different from $H$ this follows from
\cite[Lemma~2.9]{FPS}. Inside $H$ the $Y$-edge itself has relative
length at most one. Relative balls in $H$ are finite by
\cite[Definition~2.1]{FPS}. Thus all differences between the chosen
projections of adjacent vertices belong to a fixed finite subset of $H$. Let $M\ge1$
bound the word lengths in this subset. Take a shortest $Y$-path from
$q'_1$ to $q'_2$. At its endpoints use any $\widehat q_1\in A_1$ and
$\widehat q_2\in A_2$, and at each intermediate vertex choose a closest
point in $H$. Summing the bound $M$ over the edges gives
$$
d_H(\widehat q_1,\widehat q_2)\le M d_Y(q'_1,q'_2)=M d_Y(1,q).
$$
By~\eqref{eq:tree-primitive}, for every choice of the triple we have
$$
|P_i(\widehat q_0,\widehat q_1,\widehat q_2)|\le 3\|B_i\|_\infty d_H(\widehat q_1,\widehat q_2)
\le 3M\|B_i\|_\infty d_Y(1,q).
$$
Averaging over the projected triples gives
$$
\begin{aligned}
|m_i(\bar qH)|
&\le \frac{1}{|A_0|\,|A_1|\,|A_2|}
\sum_{(\widehat q_0,\widehat q_1,\widehat q_2)\in A_0\times A_1\times A_2}
\bigl|P_i(\widehat q_0,\widehat q_1,\widehat q_2)\bigr|\\
&\le 3M\|B_i\|_\infty\,d_Y(1,q).
\end{aligned}
$$
Summing the bounds for the nonzero coset means, we obtain
\begin{align*}
|c_i^\Lambda(q',q)|
&\le \sum_{\bar qH\in\Lambda/H}|m_i(\bar qH)|
\le 6\cdot 3M\|B_i\|_\infty d_Y(1,q)\\
&\le 18AM\|B_i\|_\infty\bigl(1+\mathbf d_{\mathcal C}(\beta,q(\beta))\bigr).
\end{align*}
The last inequality follows from~\eqref{eq:curve-Y-comparison} applied
to $1,q$, since $1(\beta)=\beta$. This proves~\eqref{eq:ambient-curve-bound}
with $C_i=18AM\|B_i\|_\infty$.

In particular, for $q\in\Lambda$,
$$
\frac{L_{c_i^\Lambda}(q^N)}{N}\le\frac{\sup_{q'\in\Lambda}|c_i^\Lambda(q',q^N)|}{N}
\le\frac{C_i}{N}+C_i\frac{\mathbf d_{\mathcal C}(\beta,q^N(\beta))}{N}.
$$
Taking the limit gives $\lambda_{c_i^\Lambda}(q)\le C_i\tau_{\Sigma'}(q)$.

For $q\in j_n(P_n(\Sigma))$, write $\pi(q)$ as a shortest word in the
generators of $\mathcal N$. If $L$ is the largest displacement of $\beta$
by such a generator, then $\mathbf d_{\mathcal C}(\beta,q(\beta))\le L|q|$.
For $c_i=\pi^*c_i^\Lambda$, inequality~\eqref{eq:ambient-curve-bound}
therefore gives $|c_i(q',q)|\le C_i(1+L|q|)$.
If $\pi(q)\ne1$, then $|q|\ge1$. If $\pi(q)=1$, then
$c_i(q',q)=P_i^\Lambda(1,\pi(q'),\pi(q'))=0$ by alternation.
Thus, with $A_i=C_i(1+L)$,
\begin{equation}\label{eq:family-word}
|c_i(q',q)|\le A_i|q|\qquad(q',q\in j_n(P_n(\Sigma))).
\end{equation}
\end{proof}

\begin{proof}[Proof of \textup{(ii)}]
Since $\gamma$ takes values in $j_n(P_n(\Sigma))$, we may restrict the
source class to this subgroup. We also write $\pi$ for the restriction
$j_n(P_n(\Sigma))\to\mathcal N$. This map is onto and its kernel
is amenable, so there is a bounded three-cocycle
$B$ on $\mathcal N$ with $\xi=\Gamma_b[\pi^*B]$~\cite[Corollary~4.25]{Frigerio}.
Choose $B$ with $\widetilde B$ alternating. We first treat positive genus
and write $d_{\mathcal N}(q',q)=|(q')^{-1}q|_{\mathcal N}$ for the word metric on $\mathcal N$.
For $\Sigma_1$ we have $\mathcal N\cong F_2$. 
By Lemma~\ref{lem:tree-primitive}, there exists an invariant alternating
$P\colon\mathcal N^3\to\R$ with $\delta P=\widetilde B$
and the bound in~\eqref{eq:tree-primitive}. Let $c$ be the corresponding
inhomogeneous two-cochain, given by
$$
c(q',q)=P(1,q',q'q)\qquad(q',q\in\mathcal N).
$$
Then
$$
\delta c=B,\qquad |c(q',q)|\le 3\|B\|_\infty d_{\mathcal N}(q',q'q)=3\|B\|_\infty|q|_{\mathcal N}.
$$

Suppose $g\ge2$ and identify $\mathcal N$ with $\pi_1(\Sigma_g,z)$ via $j_1$. Since
$H^3(\mathcal N;\R)=0$, choose an invariant alternating vertex cochain
$P$ with $\delta P=\widetilde B$. The Cayley graph of $\mathcal N$ is hyperbolic.
By~\cite[Lemma~III.H.2.6]{BH}, there is an integer $r\ge2$ with the
following property. In any nonconstant closed edge path one can replace
a subpath $s_1$ by a shorter path $s_2$ with the same endpoints and
$|s_1|+|s_2|\le r$. If an edge is immediately followed by its reverse,
simply delete the two edges.

Let $s_0=(q_1,\ldots,q_{m+1}=q_1)$ be a closed edge path with $m\le r$.
Summing $\delta P=\widetilde B$ on $(q,q_1,q_j,q_{j+1})$ gives
$$
 I_q(s_0)=I_{q_1}(s_0)-\sum_{j=1}^m\widetilde B(q,q_1,q_j,q_{j+1}),
$$
since the terms $P(q,q_1,q_{j+1})-P(q,q_1,q_j)$ sum to zero.
By invariance, $I_{q_1}(s_0)=I_1(q_1^{-1}s_0)$, where $q_1^{-1}s_0$
is the translate of the path starting at $1$. Only finitely many paths of
length at most $r$ start at $1$, since the generating set is finite. Thus
$$
 |I_q(s_0)|\le
 \max_{\substack{s:1\to1\\|s|\le r}}|I_1(s)|+r\|B\|_\infty=:K .
$$
If $s'$ is obtained from a closed path $s$ by the replacement above,
following $s_1$ and then $s_2$ in reverse gives a closed path $s_0$
of length at most $r$. By alternation of $P$,
$$
I_q(s)-I_q(s')=I_q(s_1)-I_q(s_2)=I_q(s_0).
$$
Each replacement shortens $s$ by at least one edge. After at most $|s|$
replacements we reach the constant path, whose edge sum is zero.
Thus $|I_q(s)|\le K|s|$. Lemma~\ref{lem:path-primitive} gives an
invariant primitive $Q$ of $\widetilde B$ with
$$
|Q(q_1,q_2,q_3)|\le C_B d_{\mathcal N}(q_2,q_3),\qquad C_B=2K+\|B\|_\infty.
$$
Putting $c(q',q)=Q(1,q',q'q)$ gives $\delta c=B$ and
$|c(q',q)|\le C_B|q|_{\mathcal N}$.

For each surface of positive genus take $c_\xi=\pi^*c$ on
$j_n(P_n(\Sigma))$, with $C_B=3\|B\|_\infty$ in the torus case. Then
$$
\delta c_\xi=\pi^*B,\qquad
\Gamma_b[\delta c_\xi]=\xi,\qquad |c_\xi(q',q)|\le C_B|\pi(q)|_{\mathcal N}=C_B|q|.
$$

For $D$ and $\Sigma_0$, the stabilizers of the Farey vertices in $\mathcal N$
are cyclic. Thus $[B]$ has a bounded $\mathcal N$-invariant alternating
representative $B_{\mathcal V}\colon\mathcal V^4\to\R$~\cite[Theorem~4.27]{Frigerio}.
Here the invariant alternating cochain complex on $\mathcal V$ has
zero ordinary cohomology in degree three. Indeed, the oriented chains
of the full simplex on $\mathcal V$, starting with edges in degree zero,
resolve $\ker(\R[\mathcal V]\to\R)$, where each vertex maps to $1$.
The Farey edges and triangles give a resolution of the same module of
length one~\cite[Theorems~5 and~11, in rank two]{AGM}. Both resolutions
are projective over $\R\mathcal N$ since a set of at least two distinct Farey
vertices has finite stabilizer. Applying $\operatorname{Hom}_{\R\mathcal N}(-,\R)$
gives the stated vanishing, since vertex-cochain degree three corresponds
to resolution degree two.
Choose an invariant alternating $P\colon\mathcal V^3\to\R$ with $\delta P=B_{\mathcal V}$.

For an oriented Farey triangle $T=[\beta_1,\beta_2,\beta_3]$, let
$\partial T$ be its oriented boundary path. Its edge sum at $\beta_0$ is
$$
I_{\beta_0}(\partial T)=P(\beta_1,\beta_2,\beta_3)
  -B_{\mathcal V}(\beta_0,\beta_1,\beta_2,\beta_3).
$$
There are finitely many $\mathcal N$-orbits of Farey triangles, since
$\mathcal N$ has finite index in $\mathrm{PSL}_2(\mathbb Z)$.
By invariance, $|P(\beta_1,\beta_2,\beta_3)|$ has a finite maximum
on these triangles. Adding $\|B_{\mathcal V}\|_\infty$ to this maximum
gives a uniform bound $K$ for $|I_{\beta_0}(\partial T)|$.
A simple cycle of length $j$ bounds a polygon formed by $j-2$ Farey
triangles. The contributions of its interior edges cancel. Splitting a
general edge loop $s$ into simple cycles and pairs of opposite edges gives
$|I_{\beta_0}(s)|\le K|s|$. Lemma~\ref{lem:path-primitive} now gives
an invariant primitive $Q$ of $B_{\mathcal V}$ with
$$
|Q(\beta_0,\beta_1,\beta_2)|\le K_\xi\mathbf d_{\mathcal C}(\beta_1,\beta_2),\qquad K_\xi=2K+\|B_{\mathcal V}\|_\infty.
$$

Fix any Farey vertex $\beta$. For $q',q\in j_n(P_n(\Sigma))$ put
$$
c_\xi(q',q)=Q(\beta,q'(\beta),(q'q)(\beta)).
$$
The pullback of $B_{\mathcal V}$ by the orbit map $q\mapsto q(\beta)$ on $\mathcal N$
represents $[B]$~\cite[Theorems~4.15 and~4.27]{Frigerio}. Thus
$\Gamma_b[\delta c_\xi]=\xi$. Since $q'$ acts by isometries,
$$
|c_\xi(q',q)|\le K_\xi\mathbf d_{\mathcal C}\bigl(q'(\beta),(q'q)(\beta)\bigr)
=K_\xi\mathbf d_{\mathcal C}(\beta,q(\beta)).
$$
Thus $K_\xi$ in~\eqref{eq:farey-primitive} is independent of $\beta$.
The word-length constant for this choice of $c_\xi$ may depend on $\beta$.
If $L$ is the largest displacement
of $\beta$ by a generator of $\mathcal N$, then
$\mathbf d_{\mathcal C}(\beta,q(\beta))\le L|q|$ for all $q\in j_n(P_n(\Sigma))$.
Hence the same $c_\xi$ satisfies the word-length estimate with $C=K_\xi L$.

For the disc and the sphere, apply~\eqref{eq:farey-primitive} to $q^N$.
Using the identity $q^N(\beta)=\pi(q)^N(\beta)$ gives
$$
\frac{L_{c_\xi}(q^N)}{N}\le\frac{\sup_{q'}|c_\xi(q',q^N)|}{N}
\le K_\xi\frac{\mathbf d_{\mathcal C}(\beta,\pi(q)^N(\beta))}{N}.
$$
Taking the limit gives
$\lambda_{c_\xi}(q)\le K_\xi\tau_{\Sigma_{0,4}}(\pi(q))$.
For $D$ the fourth puncture lies in the cap, and $\pi(q)=qZ(B_3)$.
For these two surfaces, if the source class is on $K(\Sigma,n)$,
the same construction on $\Lambda$ gives a cochain on $K(\Sigma,n)$
by pullback, since $\pi:K(\Sigma,n)\to\Lambda$
is onto with amenable kernel~\cite[Corollary~4.25]{Frigerio}.
\end{proof}

\subsection{Proof of Theorem~\ref{thm:main-space}}\label{sec:mainproof}
We first prove the $L^p$ and entropy estimates and then the linear
independence of the transferred classes.

\subsubsection{The \texorpdfstring{$L^p$}{Lp}-estimate}\label{subsec:main-lp}

For $c=c_i=\pi^*c_i^\Lambda$ use~\eqref{eq:family-word}, and for $c=c_\xi$
use Theorem~\ref{thm:curve-estimate}\textup{(ii)}. In both cases
$|c(q',q)|\le A|q|$ for all $q',q\in j_n(P_n(\Sigma))$.
In the transfer formula~\eqref{eq:transfer-slice}, $q=\gamma(f,x)$.

Fix a finite symmetric generating set of $P_n(\Sigma)$ and write
$|b|_{P_n(\Sigma)}$ for the corresponding word length. Let $C_0$ be the
maximum of $|\pi(j_n(b))|_{\mathcal N}$ over the chosen generators $b$.
By the definition of $|q|$ and the triangle inequality in $\mathcal N$,
$$
|j_n(b)|=|\pi(j_n(b))|_{\mathcal N}\le C_0|b|_{P_n(\Sigma)}\qquad(b\in P_n(\Sigma)).
$$

Let $\phi$ be a smooth isotopy from $\id$ to $f$ in $\Tau_\Sigma$.
Changing the closing paths multiplies $b_{\phi,x}$ by one braid at each
endpoint, so endpoint corrections of word length at most $M$ change its
word length by at most $2M$. For the disc and sphere our paths are those
of~\cite[proof of Theorem~2]{BrLp} and~\cite[Theorem~1.3 and Lemma~1.12]{BSsphere}.
For $g\ge2$ each closing geodesic has length at most $\operatorname{diam}(\Sigma_g)$.
On the flat torus the relative coordinate $x_2-x_1$ lifts along $s_x$ to
a straight segment of bounded length, with angular variation at most $\pi$
about each nearby lattice point, giving bounded length in the two-point
compactification~\cite[Section~2]{BMS}.

Since $j_n(b_{\phi,x})=\gamma(f,x)$, the averaged word-length
estimate~\cite[Theorem~1]{BMS} gives
$$
\int_X |\gamma(f,x)|\,\omega^n
\le C_0\int_X|b_{\phi,x}|_{P_n(\Sigma)}\,\omega^n
\le C_0\bigl(A_0\,\ell_1(\phi)+A_1\bigr).
$$
The left-hand side depends only on $f$. Taking the infimum over $\phi$ gives
\begin{equation}\label{eq:main-word-moment}
\int_X|\gamma(f,x)|\,\omega^n\le C(1+\|f\|_1).
\end{equation}

It follows that for every $k,f\in\Tau_\Sigma$,
\begin{equation}\label{eq:transfer-word}
\int_X\bigl|c\bigl(\gamma(k,f(x)),\gamma(f,x)\bigr)\bigr|\,\omega^n
\le A\int_X|\gamma(f,x)|\,\omega^n\le C_e(1+\|f\|_1)
\end{equation}
by~\eqref{eq:main-word-moment}. Hence $e=\Gamma'c$ is well defined,
$|e(k,f)|\le C_e(1+\|f\|_1)$ and $\delta e=\Gamma'_b(\delta c)$.
For $e_\xi=\Gamma'c_\xi$ this gives $[\delta e_\xi]=\xi$.
Put
$$
e_i=\Gamma'c_i,\qquad\mathcal P=\operatorname{span}_{\R}\{e_i:i\in I\}.
$$
Every element of $\mathcal P$ is a finite linear combination of the $e_i$,
so the same estimate gives~\eqref{eq:theorem-a-raw} on $\mathcal P$.
For $e=e_\xi$ or $e\in\mathcal P$ we therefore have
$$
L_e(f^N)\le\sup_k|e(k,f^N)|\le C_e(1+\|f^N\|_1).
$$
Dividing by $N$ and taking the limit gives, for $1\le p\le\infty$,
$$
0\le\lambda_e(f)\le C_e\tau_1(f)\le C_e\tau_p(f)\le C_e\|f\|_p.
$$

\subsubsection{The entropy bound}\label{subsec:main-entropy}
Fix $\beta$ as in Theorem~\ref{thm:curve-estimate}\textup{(i)}.
Every linear combination $c$ of the $c_i$ satisfies
$|c(q',q)|\le C(1+\mathbf d_{\mathcal C}(\beta,q(\beta)))$
by~\eqref{eq:ambient-curve-bound}, as does $c_\xi$ on $D$ and $\Sigma_0$
by~\eqref{eq:farey-primitive}. For $e=\Gamma'c$, \eqref{eq:transfer-slice} gives
\begin{equation}\label{eq:transferred-curve-bound}
\begin{aligned}
L_e(f)
&\le\sup_k\int_X\bigl|c\bigl(\gamma(k,f(x)),\gamma(f,x)\bigr)\bigr|\,\omega^n\\
&\le C\left(1+\int_X\mathbf d_{\mathcal C}
\bigl(\beta,\gamma(f,x)(\beta)\bigr)\,\omega^n\right).
\end{aligned}
\end{equation}

\begin{lemma}\label{lem:drift}
There is $\kappa>0$ such that, for every $f\in\Tau_\Sigma$,
$$
\lim_{N\to\infty}\frac{1}{N}\int_X\mathbf d_{\mathcal C}
\bigl(\beta,\gamma(f^N,x)(\beta)\bigr)\,\omega^n\le\kappa h(f).
$$
\end{lemma}

\begin{proof}
We follow~\cite[Section~5.A]{BMentropy}. The cocycle identity implies
$$
\mathbf d_{\mathcal C}\bigl(\beta,\gamma(f^{N+k},x)(\beta)\bigr)
\le\mathbf d_{\mathcal C}\bigl(\beta,\gamma(f^N,f^k(x))(\beta)\bigr)
+\mathbf d_{\mathcal C}\bigl(\beta,\gamma(f^k,x)(\beta)\bigr).
$$
The displacement is integrable by~\eqref{eq:main-word-moment}, since
$\mathbf d_{\mathcal C}(\beta,q(\beta))\le L|q|$, where $L$ is the largest
displacement of $\beta$ by a generator of $\mathcal N$. In positive
genus, subdividing an isotopy into $C^1$-small steps and using short
geodesics gives finite essential image for $x\mapsto\gamma(f^N,x)$
by the proof of~\cite[Lemma~3.1]{BKMS}.
By Kingman's theorem~\cite[Theorem~5]{Kingman},
$\mathbf d_{\mathcal C}(\beta,\gamma(f^N,x)(\beta))/N$ converges
almost everywhere and in $L^1(X,\omega^n)$.

For every curve class $[\eta]\in\mathcal C$ with smooth representative
$\eta$ of Riemannian length $l(\eta)$, \cite[Lemma~2.3]{MasurSchleimer}
and~\cite[Lemma~3.2]{BMentropy} give
\begin{equation}\label{eq:curve-length-comparison}
\mathbf d_{\mathcal C}(\beta,[\eta])\le\kappa\log(1+l(\eta))+C_\beta.
\end{equation}
On $\Sigma_{0,4}$ each arc crossing a fixed collar of $\beta$ has
length at least its width $w$, so the intersection number is at most
$l(\eta)/w$. For $D$ extend the metric over the cap and the maps by the identity.

Write $\|h\|_{C^1}=\|Dh\|_\infty$ for the supremum of the Riemannian
operator norm. By recurrence to $\{y:\|h_y^{-1}\|_{C^1}\le m\}$,
almost every $x$ has return times $N_k\to\infty$ for some $m=m(x)$.
Choose a smooth representative of $\beta$. The curve
$h_{f^{N_k}(x)}^{-1}f^{N_k}h_x(\beta)$ represents
$\gamma(f^{N_k},x)(\beta)$ and has length at most $m\,l(f^{N_k}(h_x(\beta)))$.
Along this subsequence \eqref{eq:curve-length-comparison} gives
\begin{align*}
\lim_{N\to\infty}\frac{\mathbf d_{\mathcal C}(\beta,\gamma(f^N,x)(\beta))}{N}
&\le \kappa\limsup_{k\to\infty}
 \frac{\log\!\left(1+m\,l(f^{N_k}(h_x(\beta)))\right)}{N_k}\\
&\le \kappa h(f).
\end{align*}
Here $1+mt\le(1+m)\max\{1,t\}$ and Yomdin's theorem~\cite[Theorem~1.4]{Yomdin}
applies to the fixed curve $h_x(\beta)$.
By $L^1$ convergence and $\omega^n(X)=1$,
\begin{align*}
\lim_{N\to\infty}\frac1N\int_X\mathbf d_{\mathcal C}
\bigl(\beta,\gamma(f^N,x)(\beta)\bigr)\,\omega^n
&=\int_X\lim_{N\to\infty}\frac{\mathbf d_{\mathcal C}
\bigl(\beta,\gamma(f^N,x)(\beta)\bigr)}{N}\,\omega^n\\
&\le\kappa h(f).
\end{align*}
\end{proof}

Apply~\eqref{eq:transferred-curve-bound} to $f^N$, divide by $N$ and use
Lemma~\ref{lem:drift}. We obtain $\lambda_e(f)\le C\kappa h(f)$
for $e\in\mathcal P$, and also for $e=e_\xi$ on $D$ and $\Sigma_0$.

\subsubsection{Linear independence}\label{subsec:main-independence}
Let $H\le\mathcal N$ be the subgroup in
Theorem~\ref{thm:curve-estimate}\textup{(i)}. For a finite set $I_0\subset I$ and $t_i\in\R$, put
$\xi=\sum_{i\in I_0}t_i[\delta c_i^\Lambda]\in\overline{EH}_b^3(\Lambda)$.
Since $c_i=\pi^*c_i^\Lambda$ and $e_i=\Gamma'c_i$, we have
$$
\sum_{i\in I_0}t_i[\delta e_i]=\overline{\Gamma}_b(\pi^*\xi).
$$
Suppose this class vanishes on $\Ham(D)$ in the disc case or on
$\operatorname{Diff}_0(\Sigma_g,\omega)$ in the closed case.
For $\Sigma\in\{D,\Sigma_0,\Sigma_1\}$, Kimura's injectivity
theorem~\cite[Theorems~1.1 and~1.3]{Kimura} gives $\pi^*\xi=0$.
Since $\pi:K(\Sigma,n)\to\Lambda$ is onto with amenable kernel,
$\pi^*$ is injective~\cite[Theorem~2.2]{Kimura}. Thus $\xi=0$.

For $g\ge2$, identify $K(\Sigma_g,1)$ with $\pi_1(\Sigma_g,z)$ via $j_1$.
Then $\pi$ is the inclusion into $\Lambda$ and $(\pi^*\xi)|_H=\xi|_H$.
We give the large-disc argument of~\cite[Lemma~5.1]{BMvolume} for this
particular $H$. Choose a smooth closed disc $U$ containing $z$ in its
interior, with $\omega(U)$ arbitrarily close to one. Such discs exhaust
the complement of a cut graph disjoint from $z$. By the capping
homomorphism~\cite[Proposition~3.19]{FM}, each of the two free generators
of $H$ has a smooth representative equal to the identity near $U$.
Moser's argument on the complement, relative to its boundary, makes
each representative area-preserving. After filling $z$ its mapping
class is trivial, so it belongs to $\operatorname{Diff}_0(\Sigma_g,\omega)$
by Moser's theorem~\cite{Moser}. Since $H$ is free, these two choices
define a homomorphism $\rho_U:H\to\operatorname{Diff}_0(\Sigma_g,\omega)$.

For $x\in\operatorname{int}U$ choose closing maps supported in
$\operatorname{int}U$. This gives the same bounded transfer class by
Subsection~\ref{subsec:transfer}. For $w\in H$, the map $\rho_U(w)$ fixes
$U$ pointwise and commutes with these closing maps, so
$\gamma(\rho_U(w),x)=w$. The part of the transfer over $U$ is therefore
$\omega(U)\,\xi|_H$. On the invariant complement a bounded representative
has integral at most $(1-\omega(U))$ times its supremum norm in absolute
value. Taking the infimum over representatives of $\pi^*\xi$ gives
$$
\bigl\|\rho_U^*\overline\Gamma_b(\pi^*\xi)-\omega(U)\,\xi|_H\bigr\|
\le(1-\omega(U))\|\pi^*\xi\|.
$$
The transferred class vanishes by assumption. Letting $\omega(U)\to1$
gives $\xi|_H=0$ in $\overline{EH}_b^3(H)$.

In every case,
$$
0=\xi|_H=\sum_{i\in I_0}t_i[(\delta c_i^\Lambda)|_H].
$$
Theorem~\ref{thm:curve-estimate}\textup{(i)} gives $t_i=0$ for every $i\in I_0$.
On a closed surface the flux quotient
$\operatorname{Diff}_0(\Sigma_g,\omega)/\Ham(\Sigma_g)$ is abelian
\cite[proof of Lemma~2.3]{BMentropy}, so restriction to $\Ham(\Sigma_g)$
is isometric~\cite[Theorem~2.1]{Kimura}. Thus $e\mapsto[\delta e]$ is
injective on $\mathcal P$ and $\dim\mathcal P=|I|=2^{\aleph_0}$.\qed

\subsection{Proof of Corollary~\ref{cor:reversible}}\label{sec:evaluation}\label{subsec:detection}
The following lemma will be used in the proof of Corollary~\ref{cor:reversible}.
\begin{lemma}\label{lem:reversible-primitive}
Fix $i_0\in I$ and take the vertex $\beta$ and the pullback
$c_0=c_{i_0}$ constructed in the proof of
Theorem~\ref{thm:curve-estimate}\textup{(i)}.
For $q\in K(\Sigma,n)$ put
$$
u(q)=
\begin{cases}
\mathbf d_{\mathcal C}(\beta,q(\beta)),&\Sigma\in\{D,\Sigma_0,\Sigma_1\},\\
|q|,&\Sigma=\Sigma_g,\ g\ge2 .
\end{cases}
$$
The cochain $c_*=c_0+\delta u$ satisfies $\delta c_*=\delta c_0$ and
$$
0\le c_*(q',q)-c_0(q',q)\le2u(q),\qquad c_*(1,q)=0,\qquad c_*(q^{-1},q)=2u(q).
$$
\end{lemma}

\begin{proof}
Both choices have $u(1)=0$, $u(q^{-1})=u(q)$ and
$u(q'q)\le u(q')+u(q)$. Applying the last inequality also to $q'=(q'q)q^{-1}$ gives
$$
0\le(\delta u)(q',q)=u(q')+u(q)-u(q'q)\le2u(q).
$$
Equality on the left holds at $q'=1$ and on the right at $q'=q^{-1}$.
Since $\widetilde c_0$ is alternating,
$$
c_0(1,q)=\widetilde c_0(1,1,q)=0,\qquad c_0(q^{-1},q)=\widetilde c_0(1,q^{-1},1)=0.
$$
This gives the two values of $c_*$. Finally $\delta^2u=0$.
\end{proof}

\begin{proof}[Proof of Corollary~\ref{cor:reversible}]
Take $c_0,c_*$ and $u$ from Lemma~\ref{lem:reversible-primitive} and put
$$
e_0=\Gamma'c_0,\qquad e_*=\Gamma'c_*,\qquad (\Gamma'u)(f)=\int_X u(\gamma(f,x))\,\omega^n .
$$
In each case there is $L>0$ such that $u(q)\le L|q|$ for all
$q\in j_n(P_n(\Sigma))$.
Thus $(\Gamma'u)(f)<\infty$ by~\eqref{eq:main-word-moment}. By
\eqref{eq:family-word} and Lemma~\ref{lem:reversible-primitive},
$|c_*(q',q)|\le(A_{i_0}+2L)|q|$ for all $q',q$ in this subgroup. Integrating as
in~\eqref{eq:transfer-word} defines $e_*$ and gives
\begin{equation}\label{eq:modified-lp-bound}
|e_*(k,f)|\le C(1+\|f\|_1),\qquad \lambda_{e_*}(f)\le C\tau_1(f)\qquad(k,f\in\Tau_\Sigma),
\end{equation}
where the second inequality follows by stabilizing as in
Subsection~\ref{subsec:main-lp}. Also $\delta e_*=\Gamma'_b(\delta c_*)=\delta e_0$, and
$[\delta e_0]\ne0$ by Theorem~\ref{thm:main-space}.

At $k=1$ the first argument of $c_*$ in~\eqref{eq:transfer-slice} is $1$.
At $k=f^{-1}$ it is $\gamma(f^{-1},f(x))=\gamma(f,x)^{-1}$.
The two values of $c_*$ in Lemma~\ref{lem:reversible-primitive} give
$$
e_*(1,f)=0,\qquad e_*(f^{-1},f)=\int_X 2u(\gamma(f,x))\,\omega^n=2(\Gamma'u)(f).
$$
Consequently,
\begin{equation}\label{eq:chosen-lift}
 (\Gamma'u)(f)=\tfrac12\bigl(e_*(f^{-1},f)-e_*(1,f)\bigr)\le L_{e_*}(f).
\end{equation}
In fact $\Gamma'(\delta u)=\delta(\Gamma'u)$. The cocycle identity for
$\gamma$ and preservation of $\omega^n$ make $\Gamma'u$ symmetric and
subadditive, so $L_{\delta(\Gamma'u)}(f)=(\Gamma'u)(f)$ by the same
two evaluations. This identifies the term giving the lower bound in
\eqref{eq:chosen-lift}. The class $[\delta e_*]$ comes from $e_0$.

\subsubsection{The disc and the sphere}
We carry out the construction in $D$. For $\Sigma=\Sigma_0$ we use
the southern hemisphere as $D$ and extend the Hamiltonians by zero
to $\Sigma_0$. In area coordinates in the interior of $D$, choose a
compactly supported radial Hamiltonian whose time-one map $r$ agrees
with $(x,y)\mapsto(-x,-y)$ on a disc centered at the origin.
Inside this disc choose two disjoint round discs $A,A'$ of equal radius
with opposite centers. Then $r(A)=A'$, $r(A')=A$, and
$r^2|_{A\cup A'}=\id$.

Choose three points in order on a diameter of $A$. Let
$\sigma_1,\sigma_2$ be the Artin braids given by positive half-twists
along the segments joining consecutive points. With the convention
$[b,b']=bb'b^{-1}(b')^{-1}$, we realize the pure braid
$$
b_0=[\sigma_1^2,\sigma_2^2]=\sigma_1^2\sigma_2^2\sigma_1^{-2}\sigma_2^{-2}
$$
by a Hamiltonian isotopy supported in $A$ whose time-one map $\varphi$
fixes three disjoint open discs $D_1,D_2,D_3$ pointwise, one about each
of the chosen points. Each full twist is obtained by a radial Hamiltonian
making one full turn on a disc containing the indicated pair and supported
away from the third point.
Put $f=\varphi(r\varphi^{-1}r^{-1})$. Since $r^2$ is the identity on $A$
and $\varphi$ is supported in $A$, we have $r^2\varphi r^{-2}=\varphi$. Hence
$rfr^{-1}=(r\varphi r^{-1})\varphi^{-1}=f^{-1}$.
On the sphere choose an open disc $D_4$ in the interior of the northern
hemisphere. In both cases put $E=D_1\times\cdots\times D_n$, where
$n=3$ for the disc and $n=4$ for the sphere.
Every $x\in E$ is fixed by $f$. Let $q_0$ be the image of
$b_0$ under the standard quotient $B_3\to B_3/Z(B_3)\cong\mathrm{PSL}_2(\mathbb Z)$.
Let $\varphi_t$ be the Hamiltonian isotopy supported in $A$ realizing
$b_0$. For every $t$, the map $r\varphi_t^{-1}r^{-1}$ is supported in
$A'=r(A)$, so it fixes every coordinate of every $x\in E$. Hence the
isotopy $f_t=\varphi_t(r\varphi_t^{-1}r^{-1})$ from $\id$ to $f$ satisfies
$$
f_t(x)=\varphi_t(x)\qquad(x\in E,\ 0\le t\le1).
$$
Thus $\gamma(f,x)=\gamma(\varphi,x)$ for almost every $x\in E$.
The first three strands trace $b_0$ up to a change of basepoint, and
on the sphere the fourth strand is stationary. Thus
$\pi(\gamma(f,x))$ is conjugate to $q_0$ for almost every $x\in E$.

The two matrices on the left represent the images of the full twists
$\sigma_1^2$ and $\sigma_2^2$, respectively. Their commutator represents $q_0$.
$$
\left[\begin{pmatrix}1&2\\0&1\end{pmatrix},\begin{pmatrix}1&0\\-2&1\end{pmatrix}\right]
=\begin{pmatrix}13&8\\8&5\end{pmatrix}.
$$
The matrix on the right has trace $18$.
Hence $q_0$ is pseudo-Anosov~\cite{FM} and acts loxodromically on the Farey graph
\cite[Section~4.1]{Wiest}. By Lemma~\ref{lem:reversible-primitive}
and~\eqref{eq:ambient-curve-bound},
$$
|c_*(q',q)|\le |c_0(q',q)|+2\mathbf d_{\mathcal C}(\beta,q(\beta))
\le (C_{i_0}+2)\bigl(1+\mathbf d_{\mathcal C}(\beta,q(\beta))\bigr).
$$
Integrating as in~\eqref{eq:transferred-curve-bound} and applying
Lemma~\ref{lem:drift} gives
$$
\lambda_{e_*}(k)\le(C_{i_0}+2)\kappa h(k)\qquad(k\in\Tau_\Sigma).
$$
Replace $e_0$ by $e_*$ in the basis of
$\mathcal P$. The word and curve bounds pass to finite linear combinations
by the triangle inequality. Since $\delta e_*=\delta e_0$, the transferred
classes are still independent. Thus Theorem~\ref{thm:main-space} holds for
this choice of $\mathcal P$.

For almost every $x\in E$ the cocycle identity gives
$\gamma(f^N,x)=\gamma(f,x)^N$. By the triangle inequality and the definition of stable translation length,
\begin{align*}
&\mathbf d_{\mathcal C}\bigl(\beta,\gamma(f^N,x)(\beta)\bigr)
=\mathbf d_{\mathcal C}\bigl(\beta,\gamma(f,x)^N(\beta)\bigr)\\
&\ge \lim_{k\to\infty}
\frac{\mathbf d_{\mathcal C}\bigl(\beta,\gamma(f,x)^{kN}(\beta)\bigr)}{k}
=N\tau_{\Sigma_{0,4}}\bigl(\pi(\gamma(f,x))\bigr).
\end{align*}
Since $\pi(\gamma(f,x))$ is conjugate to $q_0$, we have
$\tau_{\Sigma_{0,4}}\bigl(\pi(\gamma(f,x))\bigr)=\tau_{\Sigma_{0,4}}(q_0)$.
By~\eqref{eq:chosen-lift},
\begin{align*}
&\frac{L_{e_*}(f^N)}{N}
\ge\frac{1}{N}\int_X\mathbf d_{\mathcal C}
\bigl(\beta,\gamma(f^N,x)(\beta)\bigr)\,\omega^n\\
&\ge\frac{1}{N}\int_E\mathbf d_{\mathcal C}
\bigl(\beta,\gamma(f^N,x)(\beta)\bigr)\,\omega^n\ge\omega^n(E)\,\tau_{\Sigma_{0,4}}(q_0).
\end{align*}
Since $q_0$ acts loxodromically on the Farey graph,
letting $N\to\infty$ gives
$$
\lambda_{e_*}(f)\ge\omega^n(E)\,\tau_{\Sigma_{0,4}}(q_0)>0.
$$
Now~\eqref{eq:theorem-a-stable} gives $h(f)>0$ and $\tau_p(f)>0$
for every $1\le p\le\infty$. By Young's theorem~\cite{YoungFlow}, the
time-one map of an autonomous surface flow has zero entropy. 
Thus $f$ is non-autonomous.

In joint work with Khanevsky~\cite{BKgap}, we used a half-turn
exchanging two disjoint discs to construct an integrable Hamiltonian
diffeomorphism of zero entropy lying outside the $C^0$-closure of the
autonomous diffeomorphisms. Here the half-turn gives reversibility,
and the three-strand braid gives $\lambda_{e_*}(f)>0$ and hence $h(f)>0$.

\subsubsection{Genus at least two}\label{sec:annular-example}
Identify a nonseparating annulus in $\Sigma_g$ with a round planar
annulus in area coordinates. Choose it so that the counterclockwise
core $\alpha'$ represents, up to free homotopy, the first standard
generator of $\pi_1(\Sigma_g,z)$. Let
$\alpha$ be a small translate of $\alpha'$.
The two circles meet transversely in two points, as in
Figure~\ref{fig:annular-motions}.

Let $\varphi_t$ be an autonomous Hamiltonian flow supported in a thin
annulus about $\alpha$. Near $\alpha$ it rotates each concentric circle
through one full counterclockwise turn in time one. Put $\varphi=\varphi_1$.
Choose a Hamiltonian diffeomorphism $r$ which makes a half-turn about the
center of $\alpha'$ on a wider annulus containing the thin one. For each
rotation take a quadratic radial
Hamiltonian about its center and cut it off outside the region of
prescribed rotation.
Center a small disc $U$ at the point of $\alpha$ farthest from the
center of $\alpha'$, in the region making a full turn. The center
of $V=r(U)$ then lies beyond $\alpha$ on the line of centers. Taking
the annulus about $\alpha$ sufficiently thin and $U$ sufficiently
small makes $V$ disjoint from this annulus.

\begin{figure}[htbp]
\centering
\includegraphics[width=.76\linewidth]{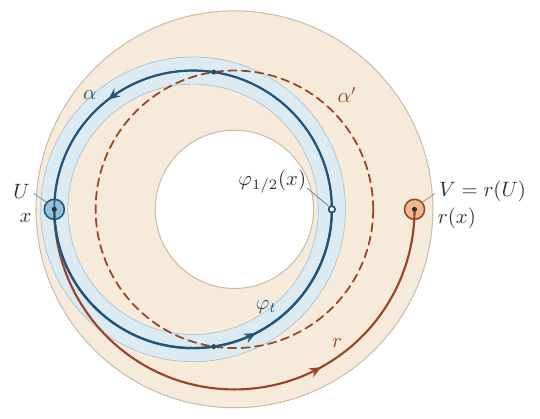}
\caption{The isotopy $\varphi_t$ carries $U$ once around the solid blue
core $\alpha$, and $\varphi=\varphi_1$ fixes $U$ pointwise. The open
point $\varphi_{1/2}(x)$ is the halfway position of the center $x$
of $U$. The half-turn $r$ about the center of the dashed core $\alpha'$
takes $U$ to $V=r(U)$, with $x$ following the solid brown arc to $r(x)$.}
\label{fig:annular-motions}
\end{figure}

For $m\ge1$, put $f_m=\varphi^m(r\varphi^{-m}r^{-1})$. Let $A$ be
a closed annulus containing the support of $\varphi$ in its interior
and on which $r$ is a half-turn. Thus $\varphi$ preserves $A$, and $r^2$ is the identity there.
If $x\notin A$, then $r^2(x)\notin A$ as well, so $\varphi$ fixes
both $x$ and $r^2(x)$. Thus $r^2$ commutes with $\varphi$ on all
of $\Sigma_g$. It follows that
$$
rf_mr^{-1}= (r\varphi^m r^{-1})(r^2\varphi^{-m}r^{-2})= (r\varphi^m r^{-1})\varphi^{-m}=f_m^{-1}.
$$

The isotopy $\varphi_t$ makes one full turn on $U$ and is the
identity on $V$, so $\varphi=\varphi_1$ fixes both discs pointwise.
Since $r(U)=V$ and $r(V)=r^2(U)=U$, the conjugate
$r\varphi^{-m}r^{-1}$ also fixes both discs pointwise. Hence so
does $f_m$. Take the isotopy from $\id$ to $f_m$
which first follows $r\varphi_{-mt}r^{-1}$ and then follows
$\varphi_{mt}(r\varphi^{-m}r^{-1})$, with $0\le t\le1$ in each part.

Let $x\in U$ and put $y=r(x)\in V$. During the first part, $x$
is fixed because $r^{-1}(x)\in V$, while $y$ follows the loop
$t\mapsto r(\varphi_{-mt}(x))$ and returns to $y$. During the
second part, $y$ is fixed and $x$ follows the loop
$t\mapsto\varphi_{mt}(x)$. Thus the trajectory of $x$ is freely
homotopic to $\alpha^m$, and that of $y$ to $r(\alpha)^{-m}$.
Since $r$ is isotopic to $\id$, the latter is freely homotopic
to $\alpha^{-m}$.

Let $q_\alpha\in\mathcal N$ be the image under $j_1$ of the first
standard generator of $\pi_1(\Sigma_g,z)$. The oriented curves $\alpha'$
and $\alpha$ both represent the free homotopy class of this generator. Every word representing
a conjugate of the $k$-th power of this generator has exponent sum
$k$ in that generator. Thus
$$
|q|\ge |k|\quad\text{if $q$ is conjugate to $q_\alpha^k$ in $\mathcal N$.}
$$
The map $f_m$ fixes $U$ pointwise. For almost every $x\in U$,
$\gamma(f_m,x)$ is conjugate to $q_\alpha^m$. The cocycle identity therefore gives
$$
\gamma(f_m^N,x)=\gamma(f_m,x)^N,\qquad |\gamma(f_m^N,x)|\ge mN.
$$
Consequently,
$$
\frac{L_{e_*}(f_m^N)}N\ge\frac{(\Gamma'u)(f_m^N)}N\ge\frac1N\int_U|\gamma(f_m^N,x)|\,\omega\ge m\omega(U).
$$
Passing to the limit and using~\eqref{eq:modified-lp-bound}, we obtain
$$
\lambda_{e_*}(f_m)\ge m\omega(U)>0,\qquad\tau_p(f_m)\ge\tau_1(f_m)\ge\frac{m\omega(U)}{C}>0.
$$
The same $e_*$ works for every $m\ge1$. Since these lower bounds tend
to infinity, the family contains infinitely many distinct maps.

Take $A$ concentric with $\alpha'$. Puncture it at $x\in U$ and $y\in V$
and cap each boundary circle with a once-punctured disc. Let $\zeta$ be
the outer boundary of the thin annulus about $\alpha$ in
Figure~\ref{fig:annular-motions}. The circles $\zeta$ and $r(\zeta)$
intersect twice and both enclose the inner cap puncture. Only $\zeta$
encloses $x$, and only $r(\zeta)$ encloses $y$. Thus each complementary
disc contains one puncture, so the two curves fill the four-punctured sphere.

By the twist formula~\cite[Fact~4.7]{FM}, the relative class of $f_m$ is
$T_\zeta^{\pm m}T_{r(\zeta)}^{\mp m}$, where $T_\eta$ denotes the
positive Dehn twist about $\eta$. The inner boundary twists are peripheral.
Penner's theorem~\cite[Theorem~14.4]{FM} gives a pseudo-Anosov class for
every $m\ge1$. Hence the capped map has positive entropy
by~\cite[Theorem~7.7(a)]{Boyland}. Since it fixes both caps pointwise,
$h(f_m)\ge h(f_m|_A)>0$. Thus $f_m$ is non-autonomous by~\cite{YoungFlow}.

The time-one map $\varphi_1$ is autonomous and hence has zero entropy. For almost
every $x\in U$, the element $\gamma(\varphi_1^N,x)$ is conjugate to $q_\alpha^N$, so
$$
L_{e_*}(\varphi_1^N)\ge (\Gamma'u)(\varphi_1^N)\ge\int_U|\gamma(\varphi_1^N,x)|\,\omega\ge N\omega(U).
$$
Hence $\lambda_{e_*}(\varphi_1)\ge\omega(U)>0$. The entropy bound in
Theorem~\ref{thm:main-space} gives $e_*\notin\mathcal P$.
\end{proof}

\section{Final remarks}\label{sec:applications}

The $L^1$-estimate in Theorem~\ref{thm:main-space} gives lower bounds
for the $L^p$-norms of iterates. Namely, if
$L_e(k)\le C(1+\|k\|_1)$ for all $k$, then
$$
\|f^N\|_p\ge N\tau_p(f)\ge N\tau_1(f)\ge N\lambda_e(f)/C.
$$
If also $\lambda_e(f)\le B h(f)$, then $h(f)\ge\lambda_e(f)/B$.

\subsection{Dependence on the primitive}

\begin{remark}\label{rem:primitive-choice}
Take the flow $(x,y)\mapsto(\mathrm e^t x,\mathrm e^{-t}y)$ on
$\mathbb R^2$. It has a saddle at the origin. Its vector field
$X=x\partial_x-y\partial_y$ satisfies
$$
\iota_X(dx\wedge dy)=x\,dy+y\,dx=d(xy),
$$
so the flow is generated by $H(x,y)=xy$.

Choose an area chart $(x,y)$ on $\Sigma$ in which $\omega=dx\wedge dy$.
Let $\chi$ be a smooth function supported in the unit disc of $\mathbb R^2$
and equal to $1$ near the origin. For sufficiently small $\varepsilon>0$,
put
$H_\varepsilon(x,y)=xy\,\chi(x/\varepsilon,y/\varepsilon)$.
Extend $H_\varepsilon$ by zero outside the chart and let $f_\varepsilon$
be its time-one map. Since $H_\varepsilon=xy$ near the origin,
$f_\varepsilon$ fixes the origin and
$$
D_0(f_\varepsilon^N)=(D_0f_\varepsilon)^N=\begin{pmatrix}\mathrm e^N&0\\0&\mathrm e^{-N}\end{pmatrix}\qquad(N\ge1).
$$

In the area chart the Euclidean speed of the flow is $|\nabla H_\varepsilon|$.
Since $(\nabla H_\varepsilon)(\varepsilon x,\varepsilon y)
=\varepsilon\nabla(xy\chi(x,y))$, uniform comparison of the two metrics
bounds the Riemannian speed of every trajectory by $C\varepsilon$.
The flow is supported in a disc of area $\pi\varepsilon^2$, so its
$L^p$-length gives
$$
\|f_\varepsilon\|_p\le C\varepsilon(\pi\varepsilon^2)^{1/p}
\quad(1\le p<\infty),\qquad\|f_\varepsilon\|_\infty\le C\varepsilon.
$$
Since $f_\varepsilon$ is autonomous, $h(f_\varepsilon)=0$
by~\cite{YoungFlow}. For $\Sigma=D$ we apply this result after
extending the flow by the identity over a cap.

Now take $0\ne e_0\in\mathcal P$ and put $e=e_0+\delta J$, where
$$
J(f)=\log_2\max\{\|Df\|_\infty,\|D(f^{-1})\|_\infty\}.
$$
Here $\|Df\|_\infty$ is the supremum of the Riemannian operator norm
of $D_xf$ over $x\in\Sigma$. Since $\delta e=\delta e_0$,
Theorem~\ref{thm:main-space} gives $[\delta e]=[\delta e_0]\ne0$.

The chain rule gives $J(kf)\le J(k)+J(f)$. Applying this also to
$k=(kf)f^{-1}$ and using $J(f^{-1})=J(f)$, we obtain
$$
0\le(\delta J)(k,f)=J(k)+J(f)-J(kf)\le 2J(f).
$$
The two bounds are attained at $k=1$ and $k=f^{-1}$, respectively.
Thus $L_{\delta J}(f)=J(f)$, and the triangle inequality for
oscillation gives
$$
\bigl|L_e(f)-J(f)\bigr|\le L_{e_0}(f).
$$
In particular, $L_e(f)<\infty$ for every $f\in\Tau_\Sigma$, so
$\lambda_e$ exists by Proposition~\ref{prop:osc}.

By Theorem~\ref{thm:main-space},
$0\le\lambda_{e_0}(f_\varepsilon)\le B_{e_0}h(f_\varepsilon)=0$.
Applying the last oscillation estimate to $f_\varepsilon^N$ and
dividing by $N$ gives
$$
\left|\frac{L_e(f_\varepsilon^N)}{N}-\frac{J(f_\varepsilon^N)}{N}\right|
\le\frac{L_{e_0}(f_\varepsilon^N)}{N}\longrightarrow0.
$$
Since $D_0(f_\varepsilon^N)$ has eigenvalue $\mathrm e^N$, we have
$J(f_\varepsilon^N)\ge N\log_2(\mathrm e)$. Hence
$$
\lambda_e(f_\varepsilon)\ge\log_2(\mathrm e)>1,\qquad h(f_\varepsilon)=0,\qquad
\lim_{\varepsilon\to0}\|f_\varepsilon\|_p=0\qquad(1\le p\le\infty).
$$
Thus both the entropy and the $L^p$ bounds depend on the choice of
primitive, even for the fixed bounded three-cocycle $\delta e_0$.
\end{remark}

\subsection{Relation with the Gal--K\k{e}dra cocycle}\label{subsec:gal-kedra}
Let $c$ be a real two-cocycle on $\Tau_\Sigma$ such that
$\sup_h|c(f,h)|<\infty$ for every $f$. Gal and K\k{e}dra
\cite[Proposition~4.3]{GKRefine} define the length
$$
L_{\mathrm{GK}}(f)=\sup_{h,k\in\Tau_\Sigma}|c(f,h)-c(f,k)|.
$$
Write $\lambda_{\mathrm{GK}}(f)=\lim_{N\to\infty}L_{\mathrm{GK}}(f^N)/N$
for its stabilization. To compare
with~\eqref{eq:definition}, put $e_c(h,f)=c(f^{-1},h^{-1})$.
Then
$$
(\delta e_c)(k,f,g)=-(\delta c)(g^{-1},f^{-1},k^{-1})=0 .
$$
The cocycle identity gives $c(1,h)=c(1,1)$ and
$$
c(f^{-1},h)=c(f,f^{-1})+c(1,1)-c(f,f^{-1}h).
$$
Taking the oscillation in $h$ gives $L_{\mathrm{GK}}(f^{-1})=L_{\mathrm{GK}}(f)$.
Since inversion is a bijection on $\Tau_\Sigma$, we obtain
$$
2L_{e_c}(f)=\sup_{h,k\in\Tau_\Sigma}|c(f^{-1},h^{-1})-c(f^{-1},k^{-1})|=L_{\mathrm{GK}}(f).
$$
Applying this identity to $f^N$ and dividing by $N$ gives
$$
\lambda_{e_c}(f)=\frac12\lim_{N\to\infty}\frac{L_{\mathrm{GK}}(f^N)}{N}=\frac12\lambda_{\mathrm{GK}}(f).
$$

On the disc this identity has a geometric interpretation. Choose a
one-form $\vartheta$ with $d\vartheta=\omega$ and fix $z\in\operatorname{int}D$.
For $f\in\Ham(D)$, the Gal--K\k{e}dra function $\mathcal K_\vartheta(f)$
is defined up to a constant by
$d\mathcal K_\vartheta(f)=f^*\vartheta-\vartheta$~\cite{GalKedra}.
The corresponding two-cocycle is
$c(f,h)=\mathcal K_\vartheta(f)(h(z))-\mathcal K_\vartheta(f)(z)$.
The action of $\Ham(D)$ on $\operatorname{int}D$ is transitive, so
$h(z)$ ranges over the whole interior. By continuity,
$L_{\mathrm{GK}}(f)$ is the oscillation of $\mathcal K_\vartheta(f)$ on $D$, and
$$
\lambda_{e_c}(f)=\frac12\lim_{N\to\infty}\frac{\sup_{x,y\in D}
|\mathcal K_\vartheta(f^N)(x)-\mathcal K_\vartheta(f^N)(y)|}{N}.
$$
For $f\in\Ham(\Sigma_g)$, $g\ge2$, use its Hamiltonian lift and a
bounded primitive of the lifted area form~\cite[Proposition~6.1]{GalKedra}.
The same formula holds with $D$ replaced by the universal cover.

For a primitive $e$ as in~\eqref{eq:definition}, expand
$(\delta e)(h,f,g)$ and $(\delta e)(k,f,g)$ and obtain
\begin{align*}
e(h,fg)-e(k,fg)
&= e(h,f)-e(k,f)+e(hf,g)-e(kf,g)\\
&\quad+(\delta e)(h,f,g)-(\delta e)(k,f,g).
\end{align*}
The absolute value of the term in the second line
is at most $2\|\delta e\|_\infty$. Since
$2L_e(f)=\sup_{h,k\in\Tau_\Sigma}|e(h,f)-e(k,f)|$, we get
$$
\lambda_e(f)=\lim_{N\to\infty}\frac{1}{2N}\sup_{h,k\in\Tau_\Sigma}|e(h,f^N)-e(k,f^N)|.
$$
The bound $2\|\delta e\|_\infty$ concerns the cocycle identity above.
The stabilization formula is exact for every such $e$.

There is also an ordinary two-cocycle associated to each $e$, namely
$c'=\delta L_e$. Write $L_{\mathrm{GK},c'}$ for its Gal--K\k{e}dra length
and put $D_e=\|\delta e\|_\infty$. Almost subadditivity gives
$$
L_e(fh)\le L_e(f)+L_e(h)+D_e,\qquad L_e(h)\le L_e(f^{-1})+L_e(fh)+D_e.
$$
Subtracting $L_e(fh)$ in the second inequality and using the first gives
$$
-D_e\le c'(f,h)=L_e(f)+L_e(h)-L_e(fh)\le L_e(f)+L_e(f^{-1})+D_e .
$$
This bounds the oscillation in $h$ from above. For the lower bound use
$c'(f,1)=L_e(1)$ and $c'(f,f^{-1})=L_e(f)+L_e(f^{-1})-L_e(1)$. Thus
$$
L_e(f)+L_e(f^{-1})-2L_e(1)\le L_{\mathrm{GK},c'}(f)\le L_e(f)+L_e(f^{-1})+2D_e .
$$
Apply this estimate to $f^N$, divide by $N$ and use
$\lambda_e(f^{-1})=\lambda_e(f)$. We obtain
$\lambda_{\mathrm{GK},c'}(f)=2\lambda_e(f)$. Here $c'$ depends on $e$.
The geometric cocycle discussed above is determined by the symplectic data.

\bibliographystyle{plain}
\bibliography{references}

\end{document}